\documentclass[a4paper,11pt,reqno,twoside]{amsart}

\usepackage{amsmath}
\usepackage{amsfonts}
\usepackage{amssymb}
\usepackage{amsthm}
\usepackage{url}
\usepackage{mathrsfs}
\usepackage{graphicx}
\usepackage{placeins}
\newtheorem{theorem}{Theorem}[section]
\newtheorem{proposition}[theorem]{Proposition}
\newtheorem{lemma}[theorem]{Lemma}
\newtheorem{corollary}[theorem]{Corollary}
\newtheorem{remark}[theorem]{Remark}

\numberwithin{equation}{section}

\newcommand{\R}{\mathbb R}
\newcommand{\C}{\mathbb C}
\newcommand{\Hp}{\mathbb C_+}
\newcommand{\as}{a_*}
\newcommand{\Bs}{\mathcal B}
\newcommand{\Hs}{\mathcal H}
\newcommand{\M}{\mathcal M}
\newcommand{\V}{\mathcal V}
\newcommand{\W}{\mathcal W}
\newcommand{\Dform}[1]{\mathfrak D(Q_W^{#1})}
\newcommand{\Aop}{\mathsf A}
\newcommand{\dd}{\,d}
\newcommand{\ip}[2]{\langle #1,#2\rangle}
\newcommand{\supp}{\operatorname{supp}}
\newcommand{\diag}{\operatorname{diag}}
\newcommand{\comment}[1]{}

\title[The Source of the Riemann Xi-Function]{The Source of the Riemann Xi-Function}
\author[M. Suzuki]{Masatoshi Suzuki}
\date{Version of \today}
\AtBeginDocument{%
\begin{abstract}
Lagarias (2006) pointed out that, under the Riemann hypothesis and the assumption that the
nontrivial zeros are simple, there exists a system of linear ordinary differential equations
whose solution gives the Riemann xi-function and its derivative. In this paper, we use Weil's
explicit formula to construct this system explicitly without assuming the Riemann hypothesis.
We then study the evolution in reverse, following this system from the Riemann xi-function
back to its initial state, and determine how the behavior at the endpoint depends on whether
the Riemann hypothesis holds. We also give several results on the motion and distribution of
the zeros of the entire functions that arise in this process.
\end{abstract}
\maketitle
}

\begin{document}

\section{Introduction and main results}\label{section_1}

To put it somewhat poetically, this paper is a guide for a journey to the ``source'' of the
Riemann xi-function.
In 2006, Lagarias \cite{Lagarias} pointed out that, assuming the Riemann hypothesis (RH) and
the simplicity of the nontrivial zeros, one obtains a canonical system that governs the
evolution from a certain initial vector to a vector consisting of the Riemann xi-function and
its derivative. The ``source'' is a metaphor for this initial vector. 
However, for a long time the canonical system itself
remained unknown in explicit form.

With Weil's explicit formula as our guide, we construct this canonical system explicitly. Of
particular importance is the fact that we need not assume RH for this construction. We can
thus follow the evolution of the canonical system backward and visit the ``source'' of the
xi-function.
Whether this journey takes a finite or an infinite amount of time, and what awaits us at its
destination, depend on whether RH is true. Yet whether RH holds or fails, we can describe the
course of this journey explicitly.

Bon voyage.

\subsection{Background and aim of the paper}
\label{section_1_1}

Let us now explain the motivation for this paper in mathematical terms. For the Riemann
zeta-function $\zeta(s)$, we set
\[
 \xi(s):=\frac12s(s-1)\pi^{-s/2}\Gamma(s/2)\zeta(s).
\]
This definition agrees with that of the Riemann $\xi$-function in \cite{cjm, vierz} and gives
half the function denoted by $\xi$ in \cite{elf,wolf}. We also use this definition in the
numerical experiments.
Since the zeros of $\xi(s)$ coincide with the nontrivial zeros of $\zeta(s)$, RH is equivalent
to the assertion that all zeros of $\xi(1/2-iz)$ are real.

Lagarias considered the entire functions
\begin{equation}\label{eq_101}
 \begin{gathered}
 A(z):=\xi\left(\frac12-iz\right),\quad
 B(z):=i\xi'\left(\frac12-iz\right)=-A'(z),\\[5pt]
 E(z):=A(z)-iB(z),
 \end{gathered}
\end{equation}
where $\xi'$ denotes differentiation with respect to $s$. 
Note that $A(0)=\xi(1/2)\ne0$ and
$B(0)=0$. Throughout the paper, unless otherwise stated, a prime on an entire function denotes
differentiation with respect to its argument. For an entire function $F$, we set
$F^\sharp(z):=\overline{F(\bar z)}$, and we write $\Hp:=\{z\in\C:\Im z>0\}$.

Lagarias \cite[Theorem~1]{Lagarias} showed that RH is equivalent to the assertion that $E$
satisfies the Hermite--Biehler inequality
\begin{equation}\label{eq_102}
 |E^\sharp(z)|<|E(z)|,\qquad z\in\Hp,
\end{equation}
and that $E$ satisfies this inequality and has no real zeros if and only if RH and the
conjecture that the zeros of $\xi$ are simple (the simplicity conjecture, SC) both hold. 
We call an entire function satisfying \eqref{eq_102}
a Hermite--Biehler function. 

The assumption of SC is not essential for the
study of the de Branges space generated by $E$,
but it simplifies the formulation of the inverse
spectral problem.
\medskip

Assume RH and SC. Then $E/A(0)$ is a Hermite--Biehler function of genus at most $1$ with no
real zeros and satisfies $E(0)/A(0)=1$ and $E^\sharp(z)=E(-z)$. Hence, by the inverse spectral
theorem of de Branges (\cite[Theorems~IV, V]{dB61II}), there exists a system of linear
ordinary differential equations associated with $E$, called a \emph{canonical system}:
\begin{equation}\label{eq_103}
 -\partial_a
 \begin{pmatrix}
 A(a,z)\\ B(a,z)
 \end{pmatrix}
 =
 zJH_{\rm str}(a)
 \begin{pmatrix}
 A(a,z)\\ B(a,z)
 \end{pmatrix},
 \quad
 J:=\begin{pmatrix}0&-1\\1&0\end{pmatrix},
 \quad 0\leq a<L,
\end{equation}
($0<L\leq\infty$). Here $\partial_a$ denotes partial differentiation with respect to $a$. The
solution ${}^t(A(a,z),B(a,z))$ of this canonical system satisfies
\[
 (A(0,z),B(0,z))=\frac{1}{A(0)}(A(z),B(z)),
 \qquad
 \lim_{a\uparrow L}(A(a,z),B(a,z))=(1,0).
\]
(The latter limit follows from the terminal condition in Theorem~IV of the same paper and
the fact that, by $E^\sharp(z)=E(-z)$, one can take $\beta(t)$ in \cite[Theorem~V]{dB61II} to
be identically zero.) Here $H_{\rm str}$ is a locally integrable matrix-valued function that
is real symmetric and positive semidefinite almost everywhere, called the \emph{Hamiltonian}
of the canonical system. 
Following \cite[p.~502]{Wor15}, 
we call it the \emph{structure Hamiltonian} of $E$. 
In writing the canonical system in this form, we have reversed the
direction of the parameter used in \cite[Section~2]{Lagarias} 
for consistency with the main results of this paper. 

In view of this result, we may regard the normalized function $A(z)/A(0)$ as arising from the
evolution of the initial vector $(1,0)$ from upstream to downstream (in the direction of
decreasing $a$) according to a linear system governed by the Hamiltonian $H_{\rm str}$. 
Thus, all the information in $A(z)$ 
comes from the structure Hamiltonian $H_{\rm str}$ 
apart from the normalizing constant $A(0)$. 
\medskip

Lagarias expected this Hamiltonian to be positive definite, not merely positive semidefinite,
and proposed constructing it directly from arithmetic information as an approach to RH and SC.
Write $\Hs(\mathfrak E)$ for the Hilbert space (de Branges space) generated by an entire
function $\mathfrak E$ satisfying the Hermite--Biehler inequality. Lagarias noted that, for
$E$ in \eqref{eq_101}, a representation of the norm in $\Hs(E)$ resembles the spectral
side of Weil's explicit formula in number theory. This led him to suggest a connection between
the construction and the Weil distribution.

The inverse spectral theorem of de Branges determines the structure Hamiltonian for $E$
uniquely up to a suitable change of parameter (\cite[Theorem~1]{Win95}; see the proof of
Theorem~\ref{thm_403}), but finding it explicitly is generally difficult. 
In fact, for the function $E$ considered here,
it had not yet been determined.

In this paper, we exploit the connection with the Weil distribution suggested by Lagarias and
construct a canonical system by restricting the quadratic form defined by that distribution to
finite intervals. We can carry out this construction without assuming RH as long as the
quadratic form is positive definite. Under RH, we then show that the Hamiltonian of the
resulting canonical system coincides with $H_{\rm str}$. 
Our method is explicit enough to compute solutions of the canonical system numerically.
This enables us to observe visually how the $\xi$-function travels back to its ``source''
along the canonical system. 
These observations raise many new questions, which we leave for future study.

\subsection{Canonical systems and complementary entire functions}
\label{section_1_2}

We use the following conventions for the Fourier transform and inner products:
\[
 \widehat u(z)=\int_\R u(t)e^{izt}\dd t,\qquad
 \|\widehat u\|_{L^2(\R)}^2=2\pi\|u\|_{L^2(\R)}^2,
 \quad
 \ip{u}{v}\text{ is linear in the first variable},
\]
where $\|\widehat u\|_{L^2(\R)}$ is the $L^2$ norm on the real line. We define the Fourier
transform of a function on a finite interval by extending the function by zero.

For a general entire function $\mathfrak E$ satisfying the Hermite--Biehler inequality
\eqref{eq_102}, we write $\Hs(\mathfrak E)$ for the de Branges space generated by $\mathfrak
E$. We allow $\mathfrak E$ to have real zeros. Thus, $\Hs(\mathfrak E)$ is the Hilbert space
of entire functions $F$ for which $F/\mathfrak E$ and $F^\sharp/\mathfrak E$ belong to the
Hardy space $H^2(\Hp)$ of the upper half-plane. Its squared norm is given by
\[
 \|F\|_{\Hs(\mathfrak E)}^2
 =\int_\R\frac{|F(t)|^2}{|\mathfrak E(t)|^2}\dd t.
\]
\medskip

By restricting Weil's quadratic form to a finite interval, one obtains a reproducing kernel
Hilbert space and a canonical system wherever the quadratic form is positive definite
(\cite[Sections~5--6]{vierz}). In this paper, we use the fundamental matrix of this canonical
system to construct a $1$-parameter family of new pairs of entire functions from the pair
$(A,B)$ in Section~\ref{section_1_1}. Below, we describe this construction, introduce the
notation needed to state our main results, and recall relevant results from earlier work.

The entire functions $A$ and $B$ defined in Section~\ref{section_1_1} are real and even, and real
and odd, respectively (a real entire function is an entire function satisfying $F^\sharp=F$).
Let $\Gamma$ be the set of distinct zeros of $A$, and let $m_\gamma$ be the multiplicity of
$\gamma\in\Gamma$. Without RH, $\Gamma$ need not lie on the real line.

By Weil's explicit formula, the Weil distribution $W$ is given by
\[
 W(u)=\sum_{\gamma\in\Gamma}m_\gamma\widehat u(\gamma)
 \qquad(u\in C_c^\infty(\R))
\]
(see \eqref{eq_201} for an arithmetic expression).
For test functions $u,v\in C_c^\infty(\R)$, set
\begin{equation}\label{eq_104}
 Q_W(u,v):=W(u*\widetilde v)
 =\sum_{\gamma\in\Gamma}m_\gamma
 \widehat u(\gamma)
 \overline{\widehat v(\bar\gamma)},
 \qquad
 \widetilde v(t):=\overline{v(-t)}.
\end{equation}
For $a>0$, the restriction of $Q_W$ to $C_c^\infty(-a,a)$ is a closable quadratic form bounded from
below (\cite[Theorem~1.1 and Section~3]{elf}). We denote its closure by $Q_W^a$ and the
associated self-adjoint operator on $L^2(-a,a)$ by $\Aop_a$.
The spectrum of $\Aop_a$ is discrete and bounded from below (\cite[Theorem~3.6]{CCM25}), and
its infimum $\lambda_a:=\inf\sigma(\Aop_a)$ is the lowest eigenvalue. As a function of $a$,
$\lambda_a$ is continuous and is positive for sufficiently small $a>0$ (\cite[Theorems~1.3,
1.4]{elf}). Moreover, $\lambda_a$ is nonincreasing in $a$ (see Section~\ref{section_2}).
We therefore set
\begin{equation}\label{eq_105}
 a_*:=\inf\{a>0:\lambda_a\leq 0\},
 \qquad \inf\varnothing:=\infty
\end{equation}
and call $a_*$ the critical point for local positivity. Then $a_*\in(0,\infty]$, and
$a_*=\infty$ is equivalent to RH (see Section~\ref{section_2}).

In the range $0<a<a_*$ where local positivity holds, $Q_W^a$ satisfies
\begin{equation}\label{eq_106}
 Q_W^a(u,u)\geq\lambda_a\|u\|_{L^2(-a,a)}^2
 \qquad(u\in\Dform{a},\ \lambda_a>0),
\end{equation}
where $\Dform{a}$ denotes the form domain of $Q_W^a$. This domain is a Hilbert space with
inner product $Q_W^a(u,v)$, obtained by completing $C_c^\infty(-a,a)$ with respect to the same
inner product. On its Fourier image
\begin{equation}\label{eq_107}
 \Bs_a:=\{\widehat u:u\in\Dform{a}\}
\end{equation}
we define the inner product
\[
 \langle\widehat u,\widehat v\rangle_{\Bs_a}
 :=Q_W^a(u,v).
\]
The spaces $\Bs_a$ form a chain with isometric inclusions as $a$ increases
(\cite[Proposition~5.1]{vierz}). We set $\Bs_0:=\{0\}$ and $J_0:=0$. Since $\Dform{a}\subset
L^2(-a,a)$, every element of $\Bs_a$ is an entire function of exponential type at most $a$.
Moreover, by \eqref{eq_106}, evaluation at each point is a bounded linear functional on
$\Bs_a$. Hence $\Bs_a$ is a reproducing kernel Hilbert space of entire functions. We denote
its reproducing kernel by $J_a(w,z)$.

For each $0\leq a<a_*$, one obtains a fundamental matrix whose entries are real entire
functions,
\begin{equation}\label{eq_108}
 U_a(z)=
 \begin{pmatrix}
  U_{a,11}(z)&U_{a,12}(z)\\
  -B_a(z)&A_a(z)
 \end{pmatrix},
 \qquad
 U_0(z)=I_2,\quad \det U_a(z)=1
\end{equation}
(\cite[Propositions~5.4, 5.5]{vierz}). 
Here $A_a$ and $B_a$ are real entire functions, even and odd,
respectively. For $a>0$, we have $A_a(0)=1$, and both functions have only real simple zeros
and no common zeros (\cite[Proposition~5.2]{vierz}). At $a=0$, we set $(A_0,B_0)=(1,0)$. For
$0<a<a_*$, denote the positive zeros of $A_a$ in increasing order by $\lambda_n(a)$. For
$T>0$, we define
\begin{equation}\label{eq_109}
 N_{\rm loc}(a,T):=\#\{n:0<\lambda_n(a)\le T\}
\end{equation}
and set $N_{\rm loc}(0,T)=0$.

By \cite[Theorem~6.2]{vierz}, the fundamental matrix $U_a(z)$ is locally absolutely continuous
in $a$ for each $z \in \C$ and satisfies the canonical system almost everywhere: 
\begin{equation}\label{eq_110}
 \partial_a U_a(z)J=zU_a(z)H(a),\qquad
 H(a)=\diag(\gamma(a)^{-1},\gamma(a)), 
\end{equation}
where $J$ is the matrix in \eqref{eq_103}, and $\diag(x,y)$ denotes the diagonal
matrix with diagonal entries $x$ and $y$. 
The function $\gamma$ is positive almost everywhere, and
$\gamma,\gamma^{-1}$ are locally integrable on $[0,a_*)$. Moreover, by
\cite[Corollary~6.3]{vierz},
\begin{equation}\label{eq_111}
 \gamma(a)=\partial_a J_a(0,0). 
\end{equation}
We do not need RH for the construction above.

Using this fundamental matrix, we define
\begin{equation}\label{eq_112}
 \begin{pmatrix}D_a(z)\\C_a(z)\end{pmatrix}
 :=U_a(z)^{-1}
 \begin{pmatrix}B(z)\\A(z)\end{pmatrix},
 \qquad E_a(z):=C_a(z)-iD_a(z)
\end{equation}
for $0\leq a<a_*$. 
In particular, $(C_0,D_0)=(A,B)$. 
We call $C_a$ and $D_a$ the \emph{complementary entire functions}. We also define the \emph{complementary kernel} by
\begin{equation}\label{eq_113}
 K_a(w,z):=
 \frac{\overline{C_a(w)}D_a(z)
       -\overline{D_a(w)}C_a(z)}
      {\pi(z-\bar w)}.
\end{equation}
Although this kernel is defined without assuming RH, 
it need not be positive semidefinite in general.
As we show in Section~\ref{section_2}, $(C_a,D_a)$ satisfies a canonical system of the same
form as \eqref{eq_103}:
\begin{equation}\label{eq_114}
 -\partial_a
 \begin{pmatrix}C_a(z)\\D_a(z)\end{pmatrix}
 =
 zJH(a)
 \begin{pmatrix}C_a(z)\\D_a(z)\end{pmatrix}.
\end{equation}
Under RH and SC, 
the vector ${}^t(C_a,D_a)/A(0)$ gives an explicit realization of the solution of
\eqref{eq_103} (Main Theorems I and II below).

\subsection{Main results under RH}
\label{section_1_3}

We introduce notation to be used under RH.
Arrange the distinct positive zeros of $A$ as $0<\gamma_1<\gamma_2<\cdots$. Although there
should be no confusion, we note that the indexed quantities $\gamma_n$ and the coefficient
$\gamma(a)$ of the Hamiltonian are different. We also set
\begin{equation}\label{eq_115}
 p(z):=\prod_{n=1}^\infty
 \left(1-\frac{z^2}{\gamma_n^2}\right)^{m_{\gamma_n}-1}.
\end{equation}
The Riemann--von Mangoldt formula gives $\sum_n m_{\gamma_n}/\gamma_n^2<\infty$, so this
product converges locally uniformly on $\C$ 
and accounts for the common zeros of $A$ and $B$ with
their multiplicities. In particular, $p=1$ under SC.
The factor $p$ also accounts for the common real zeros of $\Hs(E)$ with their multiplicities.
Since $U_a$ is invertible as a matrix of entire functions, 
$C_a$ and $D_a$ have the same common
zeros with the same multiplicities. We write
\begin{equation}\label{eq_116}
 \widetilde C_a:=C_a/p.
\end{equation}
Also, with $\delta_\gamma$ denoting the Dirac measure at $\gamma$, we set
\begin{equation}\label{eq_117}
 \mu_\xi:=\sum_{\gamma\in\Gamma}
 m_\gamma\delta_\gamma.
\end{equation}
The sampling map
\[
 \Bs_a~\to~ L^2(\mu_\xi),
 \qquad F~\mapsto~ F|_\Gamma
\]
embeds $\Bs_a$ isometrically into $L^2(\mu_\xi)$. We denote its closed image by
\begin{equation}\label{eq_118}
 \M_a:=\{F|_\Gamma:F\in\Bs_a\}.
\end{equation}
On adapting the realization of $\Hs(E)$ in \cite[Section~2.3]{wolf} to our definitions, we
obtain
\begin{equation}\label{eq_119}
 \mathcal T:L^2(\mu_\xi)~\to~ \Hs(E),
 \qquad
 (\mathcal T f)(z)=\frac{i}{\sqrt{\pi}}
 \sum_{\gamma\in\Gamma}m_\gamma f(\gamma)
 \frac{A(z)}{z-\gamma},
\end{equation}
which is a surjective isometry (Proposition~\ref{prop_301}). Using these maps, we define
\begin{equation} \label{eq_120}
 \W_a:=\mathcal T\M_a,\qquad
 \V_a:=\W_a^\perp,
\end{equation}
where the orthogonal complement is taken in 
the Hilbert space $\Hs(E)$.

A subspace of a de Branges space that is itself a de Branges space with respect to the inner
product of the original space is called a de Branges subspace. The structure Hamiltonian in
Section~\ref{section_1_1} describes a decreasing chain of such subspaces. If $A$ and $B$
have common real zeros, we consider the space generated by $E/p$. We call a normalization of
the parameter for which the determinant of the Hamiltonian is $1$ almost everywhere
\emph{determinant normalization}.

We denote the positive zeros of $\widetilde C_a$, listed in increasing order with
multiplicities, by $\mu_k(a)$ ($a\ge0$; we prove their simplicity in
Proposition~\ref{prop_502}). For $T>0$, define
\begin{equation}\label{eq_121}
 N_{\rm comp}(a,T):=
 \sum_{\substack{0<x\le T\\ C_a(x)=0}}\operatorname{ord}_x C_a,
 \qquad
 N_\xi(T):=\sum_{\gamma\in\Gamma\cap(0,T]}m_\gamma.
\end{equation}
In particular, $\mu_k(0)=\gamma_k$.
\medskip

With this notation, we can state the following results.
\medskip

\noindent\textbf{Main Theorem I (Theorems~\ref{thm_201}, \ref{thm_304}, \ref{thm_402}, and \ref{thm_403}).}
We can construct the complementary entire functions $C_a$ and $D_a$ unconditionally for $0\le
a<a_*$. Under RH, $E_a=C_a-iD_a$ satisfies the Hermite--Biehler inequality \eqref{eq_102}, and
\begin{equation}\label{eq_122}
 \Hs(E_a)=\V_a=\W_a^\perp
\end{equation}
holds isometrically as an equality of Hilbert spaces.
Moreover, the chain $\{\V_a\}_{a\geq0}$ exhausts all nonzero de Branges subspaces of $\Hs(E)$
having the same common real zeros as $\Hs(E)$, with the same multiplicities.
Furthermore, under determinant normalization, the structure Hamiltonian of $\Hs(E)$ discussed
in Section~\ref{section_1_1} is given by
\begin{equation}\label{eq_123}
 H_{\rm str}(a)=H(a)
 =\diag(\gamma(a)^{-1},\gamma(a)),\qquad
 \gamma(a)=\partial_a J_a(0,0), 
\end{equation}
where $a$ is precisely the parameter defining the local Weil quadratic form $Q_W^a$ on the
interval $(-a,a)$.
\medskip

\noindent\textbf{Main Theorem II (Theorem~\ref{thm_404}).}
Under RH, we have 
\begin{equation}\label{eq_124}
 C_a\to A(0)p,\qquad D_a\to0
\end{equation}
locally uniformly on $\C$ as $a\to\infty$. 
\medskip

On the other hand, under RH, \cite[Theorem~1.2]{wolf} gives
\begin{equation}\label{eq_125}
 A_a\to A/(A(0)p)
\end{equation}
locally uniformly on $\C$ as $a\to\infty$.
In this sense, $A_a$ and $C_a$ exhibit complementary limiting behavior.
\medskip

\noindent\textbf{Main Theorem III (Theorems~\ref{thm_503} and \ref{thm_504}).}
Under RH, for every finite $a\ge0$ and every $T>0$, the zero-counting functions with
multiplicities satisfy
\begin{equation}\label{eq_126}
 N_\xi(T)=N_{\rm loc}(a,T)+N_{\rm comp}(a,T)+\varepsilon(a,T),\qquad
 |\varepsilon(a,T)|\le1
\end{equation}
and the uniform error bound $1$ is optimal. 
Moreover, the $n$-th positive zero $\lambda_n(a)$
of $A_a$ and the $k$-th positive zero $\mu_k(a)$ of $\widetilde C_a$ 
cross exactly once for every $n,k\ge1$.  
Denote the value of $a$ at which they cross by
$a_{n,k}$ and the height of the crossing by
 \begin{equation}\label{eq_127}
 T_{n,k}:=\lambda_n(a_{n,k})=\mu_k(a_{n,k}).
 \end{equation}
Then
\begin{equation}\label{eq_128}
 \gamma_{n+k-1}<T_{n,k}<\gamma_{n+k}.
 \end{equation}
Furthermore, the $s$-th gap $(\gamma_s,\gamma_{s+1})$ ($s\ge1$) contains exactly $s$
crossings, and the values of $a$ at which they occur satisfy
 \begin{equation}\label{eq_129}
 a_{1,s}<a_{2,s-1}<\cdots<a_{s,1}.
 \end{equation}

\subsection{Main results if RH is false}
\label{section_1_4}

We now introduce the screw function and prepare notation for the case where RH is false.
Let $g$ be the real, even, continuous function associated with the Riemann zeta-function 
defined in \cite[(1.8)]{Su23g}. It satisfies $g(0)=0$ and $-g''=W$ (the derivative is taken in
the sense of distributions).
A continuous function $h$ on the interval $(-2a,2a)$ ($0<a\le\infty$) is called a screw
function if $h(-t)=\overline{h(t)}$ and the kernel $G_h(s,t)=h(t-s)-h(t)-h(-s)+h(0)$,
$|s|,|t|<a$, is positive semidefinite (\cite[Section~5.1, (5.1)]{KL}).

If RH is false, then $a_*<\infty$, and $g$ is a screw function on $(-2a_*,2a_*)$. This
restriction has a unique extension to a screw function on $\R$
(Proposition~\ref{prop_601}). Denote this extension by $g_*$ and its spectral measure by
$\mu_*$. That is, $\mu_*$ is the symmetric nonnegative Borel measure satisfying
\[
 g_*(t)=\int_\R
 \frac{\cos(t\lambda)-1}{\lambda^2}\dd\mu_*(\lambda),
 \qquad
 \int_\R\frac{\dd\mu_*(\lambda)}{1+\lambda^2}<\infty, 
\]
where we take the value of the integrand at $\lambda=0$ to be $-t^2/2$. We define the Weyl
function associated with this measure by
\begin{equation}\label{eq_130}
 q_*(z):=z\int_\R
 \frac{\dd\mu_*(\lambda)}{\lambda^2-z^2},
 \qquad z\in\Hp.
\end{equation}
Since the measure is finite with the indicated weight, the integral converges absolutely and
locally uniformly on $\Hp$, and $q_*$ is holomorphic on $\Hp$.
\medskip

\noindent\textbf{Main Theorem IV (Theorem~\ref{thm_603} and Corollary~\ref{cor_604}).}
If RH is false, then we have
\begin{equation}\label{eq_131}
 \frac{K_a(z,z)}{J_a(z,z)}\longrightarrow
 -\frac1\pi|B(z)-q_*(z)A(z)|^2
\end{equation}
locally uniformly on $\Hp$ as $a\uparrow a_*$. 
Moreover, $B-q_*A$ is not identically zero on $\Hp$, 
and we have
\begin{equation}\label{eq_132}
 K_a(z,z)\to-\infty,\qquad |C_a(z)D_a(z)|\to\infty
\end{equation}
locally uniformly on $\Hp$ away from the zeros of $B-q_*A$ as $a\uparrow a_*$.
Hence, by Main Theorems II and IV, the following three conditions are
equivalent:
\begin{enumerate}
\item RH holds.
\item As $a\uparrow a_*$, $(C_a,D_a)$ converges locally uniformly on $\C$ to a pair of finite-valued entire functions.
\item For every $z\in\Hp$, we have $K_a(z,z)\to0$ as $a\uparrow a_*$.
\end{enumerate}

\subsection{Relation to earlier work and organization of the paper}

Yoshida \cite{Yo92} pioneered the study of Weil's quadratic form restricted to functions
supported on a finite interval. Connes and Consani \cite{CC23} showed that 
it defines a closed quadratic form bounded from below, 
and Connes, Consani, and Moscovici \cite{CCM25} showed that the
self-adjoint operator $\Aop_a$ associated with 
the local Weil quadratic form $Q_W^a$ has discrete spectrum.
In \cite{wolf}, we proved under RH that, for each $n\ge1$,
$\lambda_n(a)\to\gamma_n$ as $a\to\infty$ and that
\eqref{eq_125} holds locally uniformly on $\C$. In
\cite{vierz}, we constructed the fundamental matrix $U_a$ and the Hamiltonian $H(a)$
associated with the chain of spaces $\{\Bs_a\}$. The present paper continues these studies.

The problem of constructing the Hamiltonian and solutions of the canonical system associated
with $E$ without assuming RH was also posed in \cite[Section~1, (1-1)--(1-3)]{jfa21}. Here we
carry out this construction by a different method, using Weil's quadratic form.
Under RH, we also show that the chain of spaces $\{\V_a\}_{a\geq0}$ obtained here corresponds
to the chains considered in \cite{aif,cjm} (Theorem~\ref{thm_407} and
Corollary~\ref{cor_408}).
\medskip

Our construction raises new questions, such as whether the coefficient $\gamma(a)$ of the
Hamiltonian is nondecreasing, how fast it grows, and what arithmetic and analytic properties
the complementary entire functions have. For example, in Section~\ref{section_7} we give some
results concerning whether $\gamma(a)$ is nondecreasing and how fast it grows, and state a
conjecture, but much remains unknown. The journey to the ``source'' of the xi-function is also
a starting point for these new questions.
\medskip

The paper is organized as follows. We first prove Main Theorems I and II in
Sections~\ref{section_2}--\ref{section_4}.
In Section~\ref{section_2}, without assuming RH, we construct the complementary entire
functions $C_a$ and $D_a$ (Theorem~\ref{thm_201}) and introduce the local Weyl function. 
We also derive an asymptotic formula for the zero-counting function of the local spectrum
(Proposition~\ref{prop_202}) and prepare material for later use, including changes of
parameter in canonical systems and Weyl disks.
In Section~\ref{section_3}, under RH, we decompose the operator of multiplication by
$1/\gamma$ on the global sampling space $L^2(\mu_\xi)$ according to the orthogonal
decomposition $L^2(\mu_\xi)=\M_a\oplus\M_a^\perp$ (Proposition~\ref{prop_302}). From this
decomposition we derive a representation of the complementary Weyl function $\Omega_a=D_a/C_a$
(Proposition~\ref{prop_303}), which we use to prove that $\V_a=\Hs(E_a)$
(Theorem~\ref{thm_304}).

In Section~\ref{section_4}, under RH, we use the ordering theorem of de Branges to
determine which subspaces are exhausted by $\{\V_a\}_{a\geq0}$ (Theorem~\ref{thm_402}), and
identify the structure Hamiltonian $H_{\rm str}$ with $H$ (Theorem~\ref{thm_403}). This
completes the proof of Main Theorem I.
In the same section, we prove Main Theorem II and deduce that the complementary kernel $K_a$
converges to zero (Theorem~\ref{thm_404}). We also clarify the relation between earlier
chains of spaces and $\{\V_a\}_{a\geq0}$ (Theorem~\ref{thm_407} and Corollary~\ref{cor_408}).

In Section~\ref{section_5}, we prove Main Theorem III under RH as follows.
Using the positive and negative indices of inertia of the off-diagonal part in the
decomposition obtained in Section~\ref{section_3}, we prove the relation \eqref{eq_126}
between the zero-counting functions (Theorem~\ref{thm_503}). Next, we derive from the
differential equations \eqref{eq_114} and \eqref{eq_206} the monotonicity of the
positive zeros of $\widetilde C_a$ and $A_a$, and combine it with Theorem~\ref{thm_503}
to prove a theorem on the crossings of zeros (Theorem~\ref{thm_504}).
Combining Proposition~\ref{prop_202} of Section~\ref{section_2} with
Theorem~\ref{thm_503}, we also obtain an asymptotic formula for the counting function of
the positive zeros of $C_a$ (Corollary~\ref{cor_505}).

In Section~\ref{section_6}, we prove Main Theorem IV as follows. If RH is false, we show that
the screw function has a unique extension at the critical point $a=a_*$
(Proposition~\ref{prop_601}), and derive the divergence of the local reproducing kernel
$J_a(z,z)$ and the convergence of the local Weyl function to $q_*$
(Proposition~\ref{prop_602}). We use these results to determine the leading term in the
divergence of the complementary kernel $K_a(z,z)$ (Theorem~\ref{thm_603}) and,
combining this with Main Theorem II, obtain equivalent conditions for RH
(Corollary~\ref{cor_604}).

In Section~\ref{section_7}, we study some properties of the coefficient $\gamma(a)$ of the
Hamiltonian. In Section~\ref{section_8}, we use numerical experiments to visualize the
motion of the positive zeros of $A_a$ and $C_a$ and the variation of $C_a$ and $D_a$ on the
real line.

\section{Local Weil quadratic forms and complementary entire functions}\label{section_2}

In this section, without assuming RH, we construct the complementary entire functions, study
their properties, and prepare results needed later.

\subsection{Local Weil quadratic forms}
The value of the Weil distribution $W$ at a test function $u\in C_c^\infty(\R)$ is given by
the following formula, obtained by substituting $f(x)=x^{-1/2}u(\log x)$ into the explicit
formula in \cite[p.~186]{Bo01}:
\begin{equation} \label{eq_201}
\aligned 
W(u)
& := \int_{-\infty}^{\infty} u(x) (e^{x/2}+e^{-x/2}) dx 
 - \sum_{n=1}^{\infty} \frac{\Lambda(n)}{\sqrt{n}} u(\log n) 
- \sum_{n=1}^{\infty} \frac{\Lambda(n)}{\sqrt{n}} u(-\log n)  \\
& \quad 
- (\log 4\pi + C_0) u(0)
- \int_{0}^{\infty} \left\{ u(x) + u(-x)-2e^{-x/2} u(0)\right\} \frac{e^{x/2}dx}{e^{x}-e^{-x}}, 
\endaligned 
\end{equation}
where $\Lambda(n)$ is the von Mangoldt function, and $C_0$ is the Euler--Mascheroni constant.

For the local closed quadratic form $Q_W^a$ in Section~\ref{section_1_2} and 
the associated operator $\Aop_a$, the form domain is
\begin{equation}\label{eq_202}
 \Dform{a}=\left\{u\in L^2(-a,a):
 \int_\R |\widehat u(t)|^2\log(2+|t|)\dd t<\infty\right\}
\end{equation}
and the norm with logarithmic weight is equivalent to the form norm
$(Q_W^a(u,u)+c\|u\|_{L^2(-a,a)}^2)^{1/2}$ for a sufficiently large constant $c>0$
(\cite[Section~3.1]{elf}). Moreover, $C_c^\infty(-a,a)$ is a form core (that is, it is dense
in the form norm) (\cite[Section~3.2]{elf}), and $\Aop_a$ has compact resolvent
(\cite[Section~4.1]{elf}).
The function $\lambda_a$ in Section~\ref{section_1_2} is nonincreasing because extension
by zero preserves the quadratic form.

Under RH, \eqref{eq_104} and approximation by elements of the form core $C_c^\infty(-a,a)$
give $Q_W^a(u,u)=\sum_{\gamma\in\Gamma}m_\gamma|\widehat u(\gamma)|^2$ for every
$u\in\Dform{a}$. In particular, if $Q_W^a(u,u)=0$, then $\widehat u$ vanishes on $\Gamma$. By
the same argument as in \cite[proof of Theorem~2]{Yo92}, 
which compares the number of zeros of 
an entire function of exponential type with 
the number of distinct zeros of the Riemann zeta-function,
we obtain $\widehat u=0$ and hence $u=0$. Thus $Q_W^a$ is positive definite for every $a>0$.
Since $\lambda_a$ is the lowest eigenvalue, we have $\lambda_a>0$. Conversely, if $\as=\infty$
for $\as$ in \eqref{eq_105}, then RH follows from Weil's positivity criterion
\cite{We52}.

\subsection{Entire functions and canonical systems}\label{section_2_2}

For a general Hermite--Biehler function $\mathfrak E=\mathfrak A-i\mathfrak B$ 
($\mathfrak A$ and $\mathfrak B$ are real entire functions), 
the reproducing kernel of the de Branges space
$\Hs(\mathfrak E)$ is given by
\begin{equation}\label{eq_203}
 K_{\mathfrak E}(w,z)=
 \frac{\overline{\mathfrak A(w)}\mathfrak B(z)
       -\overline{\mathfrak B(w)}\mathfrak A(z)}
      {\pi(z-\bar w)}
\end{equation}
(\cite[Theorem~19]{dB}). The kernel is holomorphic in the second variable and satisfies
$F(w)=\langle F,K_{\mathfrak E}(w,\cdot)\rangle_{\Hs(\mathfrak E)}$.

In the range $0<a<\as$, where the local quadratic form $Q_W^a$ is positive definite, the
reproducing kernel of the local space $\Bs_a$ introduced in Section~\ref{section_1_2} is
given by
\begin{equation}\label{eq_204}
 J_a(w,z)=\widehat{\Aop_a^{-1}e_{\bar w}}(z),\qquad e_{\bar w}(t)=e^{-i\bar w t}\quad(-a<t<a).
\end{equation}
Moreover, for $A_a$ and $B_a$ in \eqref{eq_108}, 
we have
\begin{equation}\label{eq_205}
 B_a(z)=zJ_a(0,z),\qquad
 J_a(w,z)=
 \frac{\overline{A_a(w)}B_a(z)-\overline{B_a(w)}A_a(z)}
 {z-\bar w}
\end{equation}
for every $0<a<\as$ (\cite[Proposition~5.2]{vierz}).
Hence $A_a-iB_a$ satisfies the Hermite--Biehler inequality \eqref{eq_102}. 
In particular, $\Bs_a$ is a de Branges space and we have the
isometric equality $\Bs_a=\Hs(\mathcal E_a)$ for $\mathcal E_a:=\sqrt{\pi}(A_a-iB_a)$. 

Applying \eqref{eq_110} to the second row of the fundamental matrix
\eqref{eq_108}, we obtain
\begin{equation}\label{eq_206}
 \partial_a A_a=-z\gamma(a)^{-1}B_a,\qquad
 \partial_a B_a=z\gamma(a)A_a.
\end{equation}
Moreover, for $0\le c<a<a_*$, $\Bs_c$ is a proper closed subspace of $\Bs_a$
(\cite[Proposition 5.1]{vierz}).
Furthermore, by $\det U_a=1$, the entries of $U_a^{-1}$ are real entire functions, and so are
$C_a$ and $D_a$ in \eqref{eq_112}. Applying the identity $\partial_a U_a^{-1}=zHJU_a^{-1}$,
which follows from \eqref{eq_110}, to \eqref{eq_112} gives \eqref{eq_114}. The
parity of $C_a$ and $D_a$ and their values at the origin follow from the initial condition
$(C_0,D_0)=(A,B)$ and uniqueness of solutions of the differential equation.
Multiplying both sides of \eqref{eq_112} by $U_a$ and comparing the second components
gives
\begin{equation}\label{eq_207}
 A=A_aC_a-B_aD_a.
\end{equation}
Note that $(B_a,A_a)$ and $(C_a,D_a)$
satisfy the same system of differential equations 
by \eqref{eq_206} and \eqref{eq_114}.  
These equations show that $A_aC_a-B_aD_a$
is independent of $a$. Since the respective initial values are $(0,1)$ and $(A,B)$, this also
yields \eqref{eq_207}.

The above facts about the complementary entire functions can be summarized as follows.
\begin{theorem}\label{thm_201}
For $0\le a<\as$, the complementary entire functions $C_a$ and $D_a$ 
defined by \eqref{eq_112} are real
entire functions and satisfy \eqref{eq_114}. The function $C_a$ is even and $D_a$ is odd,
with $C_a(0)=A(0)$ and $D_a(0)=0$. 
Moreover, \eqref{eq_207} holds for $A_a$ and $B_a$ in
\eqref{eq_108}.
\end{theorem}

For $0 \le a < a_*$, using the entries of the fundamental matrix $U_a$ in
\eqref{eq_108}, we define the local Weyl function $q_a$ by
\begin{equation}\label{eq_208}
 q_a(z):=\frac{U_{a,12}(z)}{A_a(z)}.
\end{equation}
It is meromorphic on $\C$ and holomorphic on $\C\setminus\R$. A function holomorphic on
$\Hp$ with nonnegative imaginary part is called a Nevanlinna function. The function $q_a$ is a
Nevanlinna function defined without assuming RH (\cite[Proposition~5.5]{vierz}).

For a $2\times2$ matrix $M=(M_{jk})$ with determinant $1$,
we define the associated linear fractional transformation
on $\C\cup\{\infty\}$ by
\begin{equation}\label{eq_209}
 M\cdot\omega:=\frac{M_{11}\omega+M_{12}}
 {M_{21}\omega+M_{22}}.
\end{equation}
In particular, for the fundamental matrix $U_a$ in
\eqref{eq_108}, we have $q_a(z)=U_a(z)\cdot0$.

\subsection{The local spectrum and the density of zeros}\label{section_2_3}

We recall the spectral representation of the local differentiation operator 
in the range $0<a<\as$, where the local quadratic form $Q_W^a$ is positive definite.
On the Hilbert space $\Dform{a}$, consider the differentiation operator $u\mapsto iu'$ with
initial domain $C_c^\infty(-a,a)$. It is symmetric with deficiency indices $(1,1)$, and the
deficiency spaces are spanned by $u_{\pm i,a}:=\Aop_a^{-1}e_{\pm i}$ ($e_z(t)=e^{-izt}$),
respectively. 
For $0\le\theta<2\pi$, the self-adjoint extension with phase $\theta$
is obtained by adding the one-dimensional space spanned by
$u_{i,a}+e^{i\theta}u_{-i,a}$ to the domain of the closure of
this operator (\cite[Section~6]{elf}).
The spectral entire function for the self-adjoint extension with phase $\theta$ is
\[
 W(a,\theta;z)=(z-i)J_a(-i,z)+e^{i\theta}(z+i)J_a(i,z)
 \qquad(0\le\theta<2\pi)
\]
and $A_a$ in \eqref{eq_108} is given by
\[
A_a(z)=\frac{W(a,\pi;z)}{W(a,\pi;0)}, 
\]
the function for phase $\pi$
normalized to have value $1$ at the origin
(\cite[Proposition~5.2]{vierz}).
The zeros of $A_a$ and $B_a$ coincide with the spectra of the
self-adjoint extensions with phases $\pi$ and $0$, respectively.
Let $\Gamma_{a,\pi}$ denote the set of zeros of $A_a$.
When we use the Fourier transform to regard the
self-adjoint extension with phase $\pi$ as an operator on $\Bs_a$, for each
$r\in\Gamma_{a,\pi}$ the function $J_a(r,\cdot)$ is an eigenfunction with eigenvalue $r$, and
$\{J_a(r,\cdot)/\sqrt{J_a(r,r)}:r\in\Gamma_{a,\pi}\}$ is an orthonormal basis of $\Bs_a$
(\cite[Proposition 2.2]{vierz}). Hence we have Parseval's identity
\begin{equation}\label{eq_210}
 \|F\|_{\Bs_a}^2=\sum_{r\in\Gamma_{a,\pi}}\frac{|F(r)|^2}{J_a(r,r)} 
\qquad (F \in \Bs_a).
\end{equation}
\medskip

To prepare for the study of the density of zeros of $C_a$ in
Section~\ref{section_5}, we determine the exponential type of
$A_a$ and derive an asymptotic formula for the counting function
of its positive zeros.
\begin{proposition}\label{prop_202} 
We do not assume RH. For any fixed $0<a<\as$, 
the exponential type of $A_a$ 
is exactly $a$, and we
have
 \begin{equation}\label{eq_211}
 N_{\rm loc}(a,T)=\frac a\pi T+o_a(T)\qquad(T\to\infty)
 \end{equation}
for the counting function in \eqref{eq_109}. 
\end{proposition}
\begin{proof} 
We say that an entire function $F$ of exponential type 
belongs to the Cartwright class if it satisfies
$\int_\R (\log^+|F(t)|)/(1+t^2)\,dt<\infty$.
By the Cartwright--Levinson theorem (\cite{Kusis}), if the entire function $A_a$ in the
Cartwright class satisfies
\begin{equation}\label{eq_212}
 \limsup_{y\to+\infty}\frac{\log|A_a(iy)|}{y}
 =\limsup_{y\to-\infty}\frac{\log|A_a(iy)|}{|y|}=a,
\end{equation}
then the number of its zeros of modulus at most $T$ in the right half-plane ($\Re z\ge0$) is
$aT/\pi+o(T)$. As noted in Section~\ref{section_1_2}, $A_a$ has only real simple zeros and
$A_a(0)=1$, so this number equals $N_{\rm loc}(a,T)$. 
Therefore it suffices to show that $A_a$
belongs to the Cartwright class and that \eqref{eq_212} holds.

First, we have $|F(z)|\ll_a e^{a|\Im z|}\|F\|_{\Bs_a}$ 
by \eqref{eq_106}, \eqref{eq_107}, 
and the Cauchy--Schwarz inequality on the finite interval. 
Combining this with \eqref{eq_205} in the case $w=\pm i$, 
we obtain $|A_a(z)|\ll_a(1+|z|)e^{a|\Im z|}$. Thus
$A_a$ has exponential type at most $a$. 
On the real line, $|A_a(t)|\ll_a 1+|t|$, so $\int_\R (\log^+|A_a(t)|)/(1+t^2)\,dt<\infty$. 
Hence $A_a$ belongs to the Cartwright class.

Next, suppose that the exponential type of $A_a$ is $b<a$, and take $c$ satisfying $b<c<a$.
For $A_a(\lambda)=0$, we have 
 \[
 J_a(\lambda,z)=-B_a(\lambda)\frac{A_a(z)}{z-\lambda}
 \]
by \eqref{eq_205}. 
The quotient on the right-hand side is entire and has exponential type at most $b$. Since
$J_a(\lambda,\cdot)\in\Bs_a$, it satisfies the integrability condition in
\eqref{eq_202}. By the Paley--Wiener theorem, the inverse Fourier transform of
$J_a(\lambda,\cdot)$ is supported in $[-c,c]$. Therefore $J_a(\lambda,\cdot)\in\Bs_c$.
However, $\Gamma_{a,\pi}$ is the set of zeros of $A_a$, and
$\{J_a(r,\cdot)/\sqrt{J_a(r,r)}:r\in\Gamma_{a,\pi}\}$ is an orthonormal basis of $\Bs_a$. Thus
the closed subspace $\Bs_c$, which contains all these basis elements, coincides with $\Bs_a$.
This contradicts $\Bs_c\subsetneq\Bs_a$ stated in Section~\ref{section_2_2}. Hence $A_a$
has exponential type $a$.

Finally, we prove \eqref{eq_212}. 
Since $A_a$ is even, the two limsups in \eqref{eq_212} coincide. 
If their common value is less than $a$, we can choose a
suitable $0<b<a$ and apply the Phragm\'en--Lindel\"of principle to $A_a(z)e^{ibz}/(z+i)^2$ in
the two quadrants of the upper half-plane. Together with the evenness of $A_a$, this implies
that the exponential type of $A_a$ is at most $b$, a contradiction. Thus
\eqref{eq_212} holds, and we obtain \eqref{eq_211}.
\end{proof}

\subsection{Parameters and Weyl functions of canonical systems} 
\label{section_2_4}

For $0<a<\as$, we set the following quantities, distinguishing the notation from the
multiplicity $m_\gamma$ of a zero $\gamma\in\Gamma$ of $A$:
\begin{equation}\label{eq_213}
 \ell_a:=\int_0^a\gamma(t)^{-1}\dd t,\qquad
 m_a:=\int_0^a\gamma(t)\dd t=J_a(0,0).
\end{equation}
We have $\ell_0=m_0=0$.
Using these quantities, we change the parameter of the canonical system \eqref{eq_114}
from determinant normalization to trace normalization, in which the trace of the Hamiltonian
is $1$ almost everywhere.
For $0\le a<\as$, we set
\begin{equation}\label{eq_214}
 x=L_a:=\ell_a+m_a
 =\int_0^a\operatorname{tr}H(t)\dd t 
\end{equation}
using \eqref{eq_213}. 
Since $L_0=0$ and $dx/da=\gamma(a)+\gamma(a)^{-1}>0$ a.e., this change of variable is
strictly increasing and locally absolutely continuous.
Denote the Hamiltonian with respect to the new parameter $x$ by $H_{\rm tr}$. It satisfies
$\operatorname{tr}H_{\rm tr}(x)=1$ a.e., and, together with the inverse change of variable, we
have
\begin{equation}\label{eq_215}
 H_{\rm tr}(L_a)=\frac{\diag(\gamma(a)^{-1},\gamma(a))}
 {\gamma(a)+\gamma(a)^{-1}},\qquad
 a=\int_0^{L_a}\sqrt{\det H_{\rm tr}(x)}\dd x.
\end{equation}
The formula for the inverse change of variable shows that the parameter in determinant
normalization is uniquely determined once its initial value is fixed.
\medskip

We now consider an arbitrary canonical system in trace normalization.
Write $H_{\rm tr}(x)$ for its Hamiltonian and $U(x,z)$ for its fundamental matrix satisfying
\[
 \partial_x U(x,z)J=zU(x,z)H_{\rm tr}(x),\qquad U(0,z)=I_2
\]
as in \eqref{eq_110}. 
For fixed $x>0$ and $z\in\Hp$, the Weyl disk is the set of values
$U(x,z)\cdot\Omega(z)$ obtained by letting $\Omega$ range over all
Nevanlinna functions and the constant $\infty$.

If the canonical system is defined on $[0,\infty)$,
the Weyl disk shrinks to a single point as $x\to\infty$
for each $z\in\Hp$ (\cite[(2.5), Theorem~2.1]{Win95}).
The function
\[
 q(z):=\lim_{x\to\infty}U(x,z)\cdot\Omega(z)
\]
is called the Weyl function of the canonical system.
The limit is taken in $\C\cup\{\infty\}$ and is independent of the choice of $\Omega$. 
For a canonical system on $[b,\infty)$, we define its Weyl function
in the same way, normalizing the fundamental matrix to $I_2$ at $b$.
The function $q$ is either a Nevanlinna function or the
constant $\infty$. 

Consider a canonical system on a finite interval $[0,x]$
and extend it to $[0,\infty)$.
Let $\Omega$ be the Weyl function of the system on $[x,\infty)$,
with its fundamental matrix normalized to $I_2$ at $x$.
Then the Weyl function of the extended canonical system is
$U(x,z)\cdot\Omega(z)$ (\cite[Lemma~2.2]{Win95}).
Hence its value at $z$ belongs to the Weyl disk.

\subsection{Auxiliary results}\label{section_2_5}

First, we prove a general lemma on the continuity of orthogonal projections onto an increasing
chain of closed subspaces and of compressions of compact operators.
\begin{lemma}\label{lem_203}
Suppose that an increasing chain $\{\mathcal M_a\}_{a\ge0}$ of closed subspaces of a Hilbert
space $\mathcal H$ satisfies
 \[
 \overline{\bigcup_{b<a}\mathcal M_b}=\mathcal M_a\ (a>0),\qquad
 \bigcap_{b>a}\mathcal M_b=\mathcal M_a\ (a\ge0),\qquad
 \mathcal M_0=\{0\},\quad\overline{\bigcup_{a>0}\mathcal M_a}=\mathcal H.
 \]
Let $P_a$ be the orthogonal projection onto $\M_a$, and set $P_a^\perp=I-P_a$. Then $P_a$ is
strongly continuous on $a\ge0$. Moreover, $P_a\to0$ $(a\to0+)$ and $P_a\to I$ $(a\to\infty)$
in the sense of strong convergence. For every compact operator $S$, the operators $P_aSP_a$
and $P_a^\perp SP_a^\perp$ are continuous in operator norm and extend continuously in operator
norm to both endpoints $a=0,\infty$.
\end{lemma}
\begin{proof}
For an increasing sequence of orthogonal projections $P_n$, we have
$\|(P_m-P_n)f\|^2=\|P_mf\|^2-\|P_nf\|^2$ whenever $m\geq n$.
This implies that $P_n$ converges strongly to the orthogonal projection onto the closure of the union. 
The case of a decreasing sequence
follows by considering the orthogonal complements. The assumptions therefore imply that $P_a$
is strongly continuous and converges strongly at both endpoints.
Moreover, strong convergence of a uniformly bounded sequence of operators is uniform on
relatively compact sets. 
Since $S$ is compact and $P_a$ is self-adjoint, $\|(P_a-P_b)S\|$ and $\|S(P_a-P_b)\|$ tend to
zero as $a\to b$.
Writing the difference of the products as the sum of two terms proves the assertion. The
argument at the endpoints is the same.
\end{proof}

We also prepare a lemma that bounds the support of a distribution in terms of the growth of
its Fourier--Laplace transform.
\begin{lemma} \label{lem_204}
Let $T$ be a tempered distribution supported in $[0,\infty)$, and let $\widehat T$ be its
Fourier--Laplace transform.
Suppose that, for some $a\ge0$, there exist constants $C>0$ and $N\ge0$ such that
$|\widehat T(x+iy)|\le C(1+|x+iy|)^N e^{-ay}$ for all $x\in\R$ and $y\ge1$.
Then $\supp T\subset[a,\infty)$.
\end{lemma}
\begin{proof}
Take arbitrary $b<a$ and $\varphi\in C_c^\infty(-\infty,b)$. Since the Fourier transform of
$e^{-yt}T$ is $\widehat T(x+iy)$, the pairing $\langle T,\varphi\rangle$ equals
 \[
 \frac1{2\pi}\int_\R \widehat T(x+iy)\left(\int_\R\varphi(t)e^{-i(x+iy)t}\dd t\right)\dd x.
 \]
This is the Fourier representation of the pairing of $e^{-yt}T$ with $e^{yt}\varphi$. Since
the support lies on the positive half-line, multiplication by the exponential is also
justified. By integration by parts, the inner integral is
$O_{\varphi,M}((1+|x+iy|)^{-M}e^{by})$ for every $M$ ($y\ge1$). Estimating the integral with
$M>N+2$ and then letting $y\to\infty$, we obtain $\langle T,\varphi\rangle=0$. 
Since $b<a$ and $\varphi\in C_c^\infty(-\infty,b)$ are arbitrary, 
$T$ vanishes on $(-\infty,a)$, and hence $\supp T\subset[a,\infty)$.
\end{proof}

To compare the zero-counting functions in Section~\ref{section_5},
we prepare the following lemma on eigenvalue counting functions,
which is a consequence of Weyl's inequalities
(\cite[Theorem 9.2.9]{BiSo87}).

\begin{lemma}
Let $S_1$ and $S_2$ be compact self-adjoint operators, and suppose that
the positive and negative indices of inertia of $S_1-S_2$ are at most
$p_+$ and $p_-$, respectively.
For $t>0$, set $n_{\ge t}(S):=\dim\operatorname{Ran}\mathbf1_{[t,\infty)}(S)$. Then
\begin{equation}\label{eq_216}
 -p_-\le n_{\ge t}(S_1)-n_{\ge t}(S_2)\le p_+.
\end{equation}
The same estimate holds with $[t,\infty)$ replaced by $(t,\infty)$.
\end{lemma}

\section{Decomposition of the global inverse operator}\label{section_3}

Throughout this section, we assume RH.

\subsection{The global sampling space}
Consider the global sampling space $L^2(\mu_\xi)$ introduced in Section~\ref{section_1_3}. It
follows from \eqref{eq_104} and approximation by elements of the form core $C_c^\infty(-a,a)$
that the sampling map $F\mapsto F|_\Gamma$ of the local space $\Bs_a$ is an isometry.

Set $Q_\xi(z):=B(z)/A(z)$. Logarithmic differentiation of the Hadamard product gives 
\begin{equation}\label{eq_301}
 Q_\xi(z)=\sum_{\gamma>0}m_\gamma
 \left(\frac1{\gamma-z}+\frac1{-\gamma-z}\right),\quad
 \frac{Q_\xi(z)-\overline{Q_\xi(w)}}{z-\bar w}
 =\sum_{\gamma\in\Gamma}\frac{m_\gamma}{(\gamma-z)(\gamma-\bar w)}
\end{equation}
away from the poles. 
The symmetrized sum converges absolutely and locally uniformly, and $\Im (Q_\xi)>0$ on
$\Hp$. This gives the following result.

\begin{proposition}\label{prop_301}
The map $\mathcal T$ in \eqref{eq_119} is a surjective isometry.
\end{proposition}
\begin{proof}
By the Cauchy--Schwarz inequality, the series
$\sum_{\gamma\in\Gamma}m_\gamma f(\gamma)/(z-\gamma)$
converges absolutely and uniformly on every compact subset of $\C\setminus\Gamma$.
Multiplication by $A$ removes its poles, so $\mathcal T f$ is an entire function. 
If $\mathcal T f=0$, 
then we obtain $f(\gamma)=0$ for all $\gamma\in\Gamma$ 
by taking the residue of $(\mathcal T f)/A$ at each $\gamma\in\Gamma$. Hence $f=0$. 
The same estimate and the maximum modulus principle show that evaluation
at every point of $\C$ is bounded. Thus we may regard the image as a reproducing kernel
Hilbert space with the induced norm.
For $w\in\C\setminus\Gamma$, it follows from \eqref{eq_119}
that the evaluation functional at $w$ is represented by the element
$-i\overline{A(w)}/(\sqrt{\pi}(\bar w-\gamma))$ of $L^2(\mu_\xi)$.
Hence, the reproducing kernel of the image is
\[
 \frac{\overline{A(w)}A(z)}{\pi}
 \sum_{\gamma\in\Gamma}\frac{m_\gamma}{(\gamma-z)(\gamma-\bar w)}
\]
for $w,z\in\C\setminus\Gamma$. 
By \eqref{eq_203} and \eqref{eq_301}, this equals $K_E(w,z)$ for $z\ne\bar w$.
By continuity, the equality holds for all $w,z\in\C$.
The assertion follows from the uniqueness of a reproducing kernel Hilbert space with a given kernel.
\end{proof}

The isometric isomorphism $\mathcal T$ corresponds to those given 
in \cite[Sections 7.2--7.4]{elf} and \cite[(2.10), (2.11)]{wolf}. 
However, note that the $\xi$-function in both papers is twice
the one used here. The ratios $\mathcal T f/E$ and $Q_\xi$, the sampling measure $\mu_\xi$,
the local quadratic form $Q_W^a$, and the local reproducing kernel $J_a$ do not depend on this
constant factor. 
Furthermore, doubling $\xi$ only doubles the complementary entire functions
$C_a$ and $D_a$ and quadruples the complementary kernel $K_a$.

\subsection{Orthogonal decomposition}\label{section_3_2}

Consider the image $\M_a$ of the sampling map $\Bs_a\to L^2(\mu_\xi)$ in
Section~\ref{section_1_3} and the orthogonal projection $P_a$ onto it. Set $P_a^\perp:=I-P_a$.
In what follows, the value on the complex plane of an element of $\M_a$ means the value of the
unique corresponding element of $\Bs_a$. 
For finite $R>0$, 
we have $\overline{\bigcup_{0\le b<a}\Bs_b}=\Bs_a$ ($0<a\le R$) and 
$\bigcap_{a<b\le R}\Bs_b=\Bs_a$ ($0\le a<R$) with respect to the inner product of $\Bs_R$ 
by \cite[Proposition 5.1]{vierz}. 
The sampling map $F\mapsto F|_\Gamma$ transfers these relations to $\M_a$. 
Moreover, the union of $\M_a$ is dense by \cite[(2.9)]{wolf}. 
Thus we may apply Lemma~\ref{lem_203}, and together with the
strict inclusions of the local spaces $\Bs_a$, we obtain
\begin{equation}\label{eq_302}
 \M_a\subsetneq\M_b\quad(0\le a<b),\quad
 \overline{\bigcup_{a>0}\M_a}=L^2(\mu_\xi),\quad 
P_a~\to~ I\quad\text{strongly}\ (a\to\infty).
\end{equation}
By definition \eqref{eq_120} and since $\mathcal T$ is a surjective isometry,
\begin{equation}\label{eq_303}
 \V_a=\mathcal T\M_a^\perp,\qquad \Hs(E)=\V_a\oplus\W_a.
\end{equation}

We define the operator $X$ on $L^2(\mu_\xi)$ by
\begin{equation}\label{eq_304}
 (Xf)(\gamma)=\frac{f(\gamma)}{\gamma}
\end{equation}
and call it the \emph{global inverse operator}. The operator $X$ is bounded, self-adjoint, and
Hilbert--Schmidt, with squared Hilbert--Schmidt norm $\sum_{\gamma\in\Gamma}\gamma^{-2}
\le\sum_{\gamma\in\Gamma}m_\gamma\gamma^{-2}<\infty$.

Define the function $g_0\in L^2(\mu_\xi)$ and the constant $\ell_\infty$ by
\begin{equation}\label{eq_305}
 g_0(\gamma):=\frac1\gamma,\qquad
 \ell_\infty:=\|g_0\|^2.
\end{equation}
We have $\ell_\infty=Q_\xi'(0)$ by \eqref{eq_301}.
Fix $a>0$ and define the following operators and functions:
\begin{equation}\label{eq_306}
 \begin{gathered}
 X_{a,0}:=P_aX|_{\M_a},\qquad
 X_{a,\perp}:=P_a^\perp X|_{\M_a^\perp},\\
 g_a:=P_ag_0,\qquad k_a:=P_a^\perp g_0,\qquad
 j_a:=J_a(0,\cdot).
 \end{gathered}
\end{equation}
The following proposition gives the orthogonal decomposition of the global inverse operator
$X$ with respect to $\M_a\oplus\M_a^\perp$.

\begin{proposition}\label{prop_302}
Define the operators $X_{a,0}$ and $X_{a,\perp}$ and the functions $g_a$, $k_a$, and $j_a$ by
\eqref{eq_306}. Identifying the local space $\Bs_a$ 
with its image $\M_a$ under the sampling map, we have the following identities 
for any $F\in\M_a$ and $v\in\M_a^\perp$:
\begin{gather}
 (X_{a,0}F)(w)=\frac{F(w)-F(0)A_a(w)}w,\label{eq_307}\\
 g_a(\gamma)=\frac{1-A_a(\gamma)}\gamma,\qquad k_a(\gamma)=\frac{A_a(\gamma)}\gamma,\label{eq_308}\\
 P_a^\perp XF=F(0)k_a,\qquad P_aXv=\ip{v}{k_a}j_a.\label{eq_309}
\end{gather}
In particular, the orthogonal decomposition of $X$ in \eqref{eq_304} is given by
 \begin{equation}\label{eq_310}
 X=\begin{pmatrix}X_{a,0}&j_a\otimes k_a\\k_a\otimes j_a&X_{a,\perp}\end{pmatrix}
 \quad\text{on }\M_a\oplus\M_a^\perp
 \end{equation}
by \eqref{eq_309}, where $u\otimes v$ denotes $f\mapsto\ip{f}{v}u$. 
Moreover, 
we have $\|g_a\|^2=\ell_a$, 
$\|j_a\|^2=m_a$, and $\|k_a\|^2=\ell_\infty-\ell_a$ 
for $\ell_a$, $m_a$, and
$\ell_\infty$ in \eqref{eq_213} and \eqref{eq_305}. 
\end{proposition}
\begin{proof}
The right-hand side of \eqref{eq_307} is an entire function of exponential type at most
$a$.
Using the representation of $A_a$ in \eqref{eq_205} and the fact that
$F,J_a(\pm i,\cdot)\in\Bs_a$, we see that the right-hand side of \eqref{eq_307}
satisfies the integrability condition in \eqref{eq_202}. 
Hence, it belongs to $\Bs_a$ by the Paley--Wiener theorem. 
At a zero $r\in\Gamma_{a,\pi}$ of $A_a$, 
the right-hand side of \eqref{eq_307} takes the value $F(r)/r$. 
On the other hand, $X_{a,0}$ coincides with
the inverse of the self-adjoint extension with phase $\pi$ of the local differentiation
operator by \cite[Theorem 3.3]{wolf}. 
Therefore, $X_{a,0}J_a(r,\cdot)=r^{-1}J_a(r,\cdot)$. 
By the self-adjointness of $X_{a,0}$
and the reproducing property of $J_a$, we obtain $(X_{a,0}F)(r)=F(r)/r$. Thus both sides of
\eqref{eq_307} coincide on $\Gamma_{a,\pi}$, and \eqref{eq_210} proves
\eqref{eq_307}.

Subtracting \eqref{eq_307} from $XF$ on $\Gamma$ gives
\[
 (P_a^\perp XF)(\gamma)=F(0)\frac{A_a(\gamma)}{\gamma}
 \qquad(\gamma\in\Gamma).
\]
The left-hand side belongs to $\M_a^\perp$, and there exists $F\in\Bs_a$ such that
$F(0)\ne0$. Hence $A_a(\gamma)/\gamma$ belongs to $\M_a^\perp$. On the other hand, the same
argument as for the right-hand side of \eqref{eq_307} shows that $(1-A_a(w))/w$ belongs
to $\Bs_a$. Thus \eqref{eq_308} follows from the orthogonal decomposition of $g_0$ with respect
to $\M_a\oplus\M_a^\perp$. Substituting this into the expression for $(P_a^\perp XF)(\gamma)$
above gives the first identity in \eqref{eq_309}.
By the reproducing property of $J_a$, we may write the first identity in \eqref{eq_309} as
$P_a^\perp X|_{\M_a}=k_a\otimes j_a$. Since $X$ is self-adjoint, taking adjoints gives
$P_aX|_{\M_a^\perp}=j_a\otimes k_a$, which is the second identity in \eqref{eq_309}. This
proves \eqref{eq_310}.

Next, by the reproducing property of $J_a$, $\|j_a\|^2=J_a(0,0)=m_a$. Moreover, at each zero
$r\in\Gamma_{a,\pi}$ of $A_a$, we have $g_a(r)=1/r$. Thus by \eqref{eq_210} and
\cite[(7.1)]{vierz},
\[
 \|g_a\|^2
 =\sum_{r\in\Gamma_{a,\pi}}\frac1{r^2J_a(r,r)}
 =\ell_a.
\]
By \eqref{eq_306}, we have $\|k_a\|^2=\|g_0\|^2-\|g_a\|^2=\ell_\infty-\ell_a$.
\end{proof}
We use the decomposition \eqref{eq_310} to prove Theorems~\ref{thm_304},
\ref{thm_404}, and \ref{thm_503}.

\subsection{The complementary Weyl function}\label{section_3_3}
Using the decomposition \eqref{eq_310}, we express $D_a/C_a$ in terms of the resolvent
of $X_{a,\perp}$.
\begin{proposition}\label{prop_303}
Let $C_a,D_a$ and $X_{a,\perp},k_a$ be as in \eqref{eq_112} and \eqref{eq_306},
respectively. 
For $a>0$ and $z\in\C\setminus\R$, define the function $c_z\in L^2(\mu_\xi)$ by
$c_z(\gamma)=(\gamma-z)^{-1}$ and set $c_{a,z}=P_ac_z$ and $c_{a,z}^\perp=P_a^\perp c_z$. 
Then $C_a(z)\ne0$, $k_a\ne0$, and the identities
 \begin{equation}\label{eq_311}
 c_{a,z}^\perp=\frac{C_a(z)}{A(z)}(I-zX_{a,\perp})^{-1}k_a
 \end{equation}
and
 \begin{equation}\label{eq_312}
 \Omega_a(z):=\frac{D_a(z)}{C_a(z)}=z\ip{(I-zX_{a,\perp})^{-1}k_a}{k_a}
 \end{equation}
hold. Moreover, \eqref{eq_312} extends to an equality of meromorphic functions on $\C$, and
$\Omega_a$ coincides with the Weyl function of the canonical system \eqref{eq_110}
restricted to $[a,\infty)$.
\end{proposition}
\begin{proof}
Use the notation of Proposition~\ref{prop_302} and let $z\in \C\setminus\R$. By
\eqref{eq_304} and \eqref{eq_305}, we have $c_z=(I-zX)^{-1}g_0$. Set
$d(z)=z\ip{c_{a,z}^\perp}{k_a}$ and $s(z)=1+zc_{a,z}(0)$.
Decomposing $(I-zX)c_z=g_0$ by means of Proposition~\ref{prop_302} gives
\begin{equation}\label{eq_313}
 (I-zX_{a,0})c_{a,z}=g_a+d(z)j_a,\quad
 (I-zX_{a,\perp})c_{a,z}^\perp=s(z)k_a.
\end{equation}
Writing the first identity as an equality of entire functions gives
\begin{equation}\label{eq_314}
 (w-z)c_{a,z}(w)=1-s(z)A_a(w)+d(z)B_a(w),\qquad
 s(z)A_a(z)-d(z)B_a(z)=1.
\end{equation}
We obtain the latter identity by taking $w=z$. Now set $F_z=(I-zX_{a,0})^{-1}g_a$ and
$G_z=(I-zX_{a,0})^{-1}j_a$. Then $c_{a,z}=F_z+dG_z$. 
By \eqref{eq_307} and \eqref{eq_308}, we have 
\begin{equation}\label{eq_315}
 F_z(w)=\frac{1-A_a(w)/A_a(z)}{w-z},\qquad
 F_z(0)=\frac{A_a(z)^{-1}-1}{z}.
\end{equation}
Moreover, we have $Q_\xi(z)=z\ip{c_z}{g_0}$ by \eqref{eq_301}, 
and $q_a(z)=z\ip{F_z}{g_a}$ 
by \cite[(8.4)]{vierz} and \eqref{eq_210}. 
The self-adjointness of $X_{a,0}$ and the reproducing property of $J_a$ give
\[
 \ip{G_z}{g_a}
 =\ip{j_a}{(I-\bar zX_{a,0})^{-1}g_a}
 =\ip{j_a}{F_{\bar z}}
 =\overline{F_{\bar z}(0)}
 =F_z(0).
\]
The last equality follows from the second identity in \eqref{eq_315} and the fact that
$A_a$ is a real entire function. Thus, by the orthogonality of $\M_a$ and $\M_a^\perp$,
\begin{align*}
 Q_\xi(z)&=z\ip{c_{a,z}}{g_a}+z\ip{c_{a,z}^\perp}{k_a}=z\ip{F_z+dG_z}{g_a}+z\ip{c_{a,z}^\perp}{k_a}\\
 &=q_a(z)+zd(z)F_z(0)+d(z)=q_a(z)+d(z)/A_a(z).
\end{align*}
On the other hand, by \eqref{eq_112} and $\det U_a=1$ we have $D_a=A_aB-U_{a,12}A$. Hence
the identity $d(z)=A_a(z)(Q_\xi(z)-q_a(z))$ obtained above, the second identity in
\eqref{eq_314}, and \eqref{eq_207} give
\begin{equation}\label{eq_316}
 d(z)=\frac{D_a(z)}{A(z)},\qquad
 s(z)=\frac{1+B_a(z)d(z)}{A_a(z)}=\frac{C_a(z)}{A(z)}.
\end{equation}
Combining this with the second identity in \eqref{eq_313} gives \eqref{eq_311}. If $s(z)=0$,
then $c_{a,z}^\perp=0$ and hence $d(z)=z\ip{c_{a,z}^\perp}{k_a}=0$, contrary to
\eqref{eq_314}. Thus $C_a(z)\ne0$ for $z\in\C\setminus\R$. 
Moreover, if $k_a=0$, then every $c_z$ belongs to $\M_a$ by \eqref{eq_311}. 
However, the linear span of the $c_z$ is dense 
by the injectivity in Proposition~\ref{prop_301} and \eqref{eq_119}, 
which contradicts the strict inclusion in \eqref{eq_302}. Hence $k_a\ne0$.

The identities $d(z)=z\ip{c_{a,z}^\perp}{k_a}$ and \eqref{eq_316} yield \eqref{eq_312}. 
Since $C_a$ and $D_a$ are entire, \eqref{eq_312} extends to an equality of meromorphic functions on
$\C$. Using the linear fractional transformation \eqref{eq_209}, we obtain
$Q_\xi(z)=U_a(z)\cdot\Omega_a(z)$ from \eqref{eq_112}.

By \cite[Proposition~7.2]{vierz}, $Q_\xi$ is the Weyl function of the canonical system
\eqref{eq_110}. Let $q$ be the Weyl function of this canonical system restricted
to $[a,\infty)$. 
By the formula relating Weyl functions described 
in Section~\ref{section_2_4} (\cite[Lemma~2.2]{Win95}), 
we have $U_a(z)\cdot q(z)=Q_\xi(z)=U_a(z)\cdot\Omega_a(z)$, 
and hence $q=\Omega_a$ by $\det U_a=1$. 
\end{proof}

\subsection{Identification of the complementary space}

Using \eqref{eq_311} and \eqref{eq_312} from Proposition~\ref{prop_303}, 
we compute the
reproducing kernel of $\V_a$ to show that $\V_a$ is the de Branges space generated by $E_a$.
\begin{theorem}\label{thm_304}
Under RH, for every $0\le a<\infty$, the function $E_a$ defined by \eqref{eq_112}
satisfies the Hermite--Biehler inequality \eqref{eq_102}, and \eqref{eq_122} holds
isometrically as an equality of Hilbert spaces of entire functions. Their reproducing kernel
is \eqref{eq_113}.
\end{theorem}
\begin{proof}
For $a=0$, $U_0=I_2$ gives $C_0=A$ and $D_0=B$, so $E_0=E$. 
Also, we have $\M_0=\{0\}$ by $\Bs_0=\{0\}$ and \eqref{eq_118}, 
and have $\V_0=\Hs(E)$ by \eqref{eq_303} and the surjectivity of $\mathcal T$. 
Thus \eqref{eq_122} holds and \eqref{eq_113} coincides with
\eqref{eq_203}.

In what follows, assume $a>0$. 
For $\Im(z)>0$, we obtain
\[
 \Im(\Omega_a(z))=\Im(z)\,\|(I-zX_{a,\perp})^{-1}k_a\|^2>0,
\]
by \eqref{eq_312},
the self-adjointness of $X_{a,\perp}$, and the resolvent identity,
where the inequality follows from $k_a\ne0$ by Proposition~\ref{prop_303}.
Using $C_a(z)\ne0$ from Proposition~\ref{prop_303}, we obtain
\[
 |C_a(z)-iD_a(z)|^2-|C_a(z)+iD_a(z)|^2
 =4|C_a(z)|^2\Im(\Omega_a(z))>0
\]
and hence $E_a$ satisfies \eqref{eq_102}.

Next, we compute the reproducing kernel of $\V_a$. By \eqref{eq_119}, the evaluation functional
$f\mapsto(\mathcal T f)(w)$ is represented by the element $i\overline{A(w)}c_{\bar
w}/\sqrt\pi$ of $L^2(\mu_\xi)$. Since $\V_a=\mathcal T\M_a^\perp$, we obtain the reproducing
kernel of $\V_a$ by projecting this element orthogonally onto $\M_a^\perp$ and applying
$\mathcal T$. Therefore, for $w,z\in\C\setminus\R$,
\[
 K_{\V_a}(w,z)
 =\frac{\overline{A(w)}A(z)}\pi
 \ip{c_{a,\bar w}^\perp}{c_{a,\bar z}^\perp}
 =\frac{\overline{A(w)}A(z)}\pi
 \ip{c_{a,z}^\perp}{c_{a,w}^\perp}.
\]
The last equality follows because $\M_a$ is invariant under complex conjugation of the sample
values and $P_a^\perp$ commutes with complex conjugation. By \eqref{eq_311}, the kernel equals
\[
 \frac{\overline{C_a(w)}C_a(z)}\pi
 \ip{(I-zX_{a,\perp})^{-1}k_a}{(I-wX_{a,\perp})^{-1}k_a}.
\]
By the self-adjointness of $X_{a,\perp}$,
\[
 \ip{(I-zX_{a,\perp})^{-1}k_a}{(I-wX_{a,\perp})^{-1}k_a}
 =\ip{(I-zX_{a,\perp})^{-1}(I-\bar wX_{a,\perp})^{-1}k_a}{k_a}
\]
and therefore, using the resolvent identity
\begin{align*}
z(I-zX_{a,\perp})^{-1}-\bar w(I-\bar wX_{a,\perp})^{-1}
=(z-\bar w)(I-zX_{a,\perp})^{-1}(I-\bar wX_{a,\perp})^{-1}
\end{align*}
and \eqref{eq_312}, we obtain, for $z\ne\bar w$,
\[
 \ip{(I-zX_{a,\perp})^{-1}k_a}{(I-wX_{a,\perp})^{-1}k_a}
 =\frac{\Omega_a(z)-\overline{\Omega_a(w)}}{z-\bar w}.
\]
Thus \eqref{eq_113} and \eqref{eq_312} give $K_{\V_a}(w,z)=K_a(w,z)$, and analytic
continuation gives this equality for all $w,z\in\C$. 
Furthermore, $K_a$ is the reproducing kernel of $\Hs(E_a)$ by \eqref{eq_203}.
Hence \eqref{eq_122} follows from the uniqueness of a reproducing kernel Hilbert
space with a given kernel. 
\end{proof}

The real zeros of $E_a$ are precisely the common real zeros of $C_a$ and $D_a$. 
Therefore,
\begin{equation}\label{eq_317}
 \widetilde E:=E/p,\qquad \widetilde E_a:=E_a/p
\end{equation}
are Hermite--Biehler functions with no real zeros. By the formula for the reproducing kernel
or the definition in terms of Hardy spaces, multiplication $F\mapsto pF$ identifies
$\Hs(\widetilde E)$ and $\Hs(E)$ isometrically, as well as $\Hs(\widetilde E_a)$ and $\V_a$.
Since $p$ is independent of $a$, dividing $C_a$ and $D_a$ by $p$ preserves \eqref{eq_114}. 
The same applies to normalization of the initial value by $A(0)$.
In particular, $K_0=K_E$.

\section{Identification of the structure Hamiltonian}\label{section_4}

As in Section~\ref{section_3}, we assume RH throughout this section.

\subsection{The chain of de Branges subspaces}

A de Branges space containing a de Branges subspace with no common real zeros itself has no
common real zeros. Thus the ordering theorem of de Branges (\cite[Theorem~I]{dB62IV}) gives
the following lemma.
\begin{lemma}\label{lem_401}
Suppose that two nonzero de Branges subspaces $\mathcal X_1$ and $\mathcal X_2$ 
with no common real zeros are contained in the same de Branges space $\mathcal H$. 
Then either $\mathcal X_1\subset\mathcal X_2$ or $\mathcal X_2\subset\mathcal X_1$.
\end{lemma}

By Theorem~\ref{thm_304}, $\V_a=\Hs(E_a)$. We now use Lemma~\ref{lem_401} to
determine which de Branges subspaces of $\Hs(E)$ are exhausted by $\{\V_a\}_{a\ge0}$.

\begin{theorem}\label{thm_402}
Let $\V_a$ be the space defined by \eqref{eq_120}. Under RH, $\V_0=\Hs(E)$,
$\V_b\subsetneq\V_a$ ($0\le a<b$), and $\bigcap_{a>0}\V_a=\{0\}$, and the chain is continuous
in the following sense:
 \begin{equation}\label{eq_401}
 \bigcap_{b<a}\V_b=\V_a\ (a>0),\qquad
 \overline{\bigcup_{b>a}\V_b}=\V_a\ (a\ge0).
 \end{equation}
Moreover, every nonzero de Branges subspace of $\Hs(E)$
having the same common real zeros as $\Hs(E)$, with the same
multiplicities, is of the form $\V_a$ for a unique $a\ge0$.
\end{theorem}
\begin{proof}
Passing to orthogonal complements, we obtain \eqref{eq_401}, the strict
inclusions, and the vanishing of the intersection from Lemma~\ref{lem_203} and
\eqref{eq_302}.
As noted at the end of Section~\ref{section_3}, $\V_a/p=\Hs(\widetilde E_a)$. Denote this
space by $\widetilde\V_a$. Let $\mathcal X$ be any nonzero de Branges subspace of
$\Hs(\widetilde E)$ with no common real zeros. By Lemma~\ref{lem_401}, $\mathcal X$ and
$\widetilde\V_a$ are comparable by inclusion.
Set $s=\sup\{a\ge0:\mathcal X\subset\widetilde\V_a\}$. The set on the right contains $0$, and
since the intersection is zero and $\mathcal X\ne\{0\}$, we have $s<\infty$. By
\eqref{eq_401}, $\mathcal X\subset\widetilde\V_s$, and if $b>s$, the ordering
theorem gives $\widetilde\V_b\subset\mathcal X$. Using \eqref{eq_401} again, we
obtain $\widetilde\V_s\subset\mathcal X$.
Thus $\mathcal X=\widetilde\V_s$. Since $\widetilde\V_b\subsetneq\widetilde\V_a$ ($0\le a<b$),
such an $s$ is unique. Multiplying both sides of $\mathcal X=\widetilde\V_s$ by $p$, we obtain
$p\mathcal X=\V_s$, which proves the last assertion of the theorem.
\end{proof}

We have now determined which de Branges subspaces of $\Hs(E)$ occur in the chain
$\{\Hs(E_a)\}_{a\ge0}$. Next, we identify the structure Hamiltonian that describes this chain.

\begin{theorem}\label{thm_403}
Under RH, with determinant normalization and the sign convention in \eqref{eq_103},
the structure Hamiltonian of $\Hs(E)$ is given by \eqref{eq_123}.
\end{theorem}
\begin{proof}
To show that the Hamiltonian $H_{\rm str}$ given by the inverse spectral theorem of de Branges
\cite[Theorem~40]{dB} coincides with the Hamiltonian $H$ in \eqref{eq_110}, we use the
fact that the Weyl function determines a trace normed Hamiltonian uniquely \cite[Theorem~1]{Win95}.
Specifically, we rewrite \eqref{eq_103} as a differential equation for a fundamental
matrix of the same form as \eqref{eq_110} and show that the Weyl functions of both
equations are $Q_\xi=B/A$.

First, consider the trace normed Hamiltonian corresponding to \eqref{eq_110}. 
Under RH, $\as=\infty$, and $L_a$ in \eqref{eq_214} satisfies $L_a\ge2a$. Hence $L_a\to\infty$ as
$a\to\infty$. Thus $H_{\rm tr}$ in \eqref{eq_215} is defined on $[0,\infty)$. By
Proposition~\ref{prop_303}, $\Omega_a$ is the Weyl function of the canonical system with
Hamiltonian $H$ restricted to $[a,\infty)$, and $Q_\xi(z)=U_a(z)\cdot\Omega_a(z)$ by
\eqref{eq_112} and \eqref{eq_209}. 
Consequently, the Weyl function corresponding to $H_{\rm tr}$ is $Q_\xi$.

On the other hand, with $\widetilde E$ as in \eqref{eq_317}, consider the Hamiltonian
$H_{\rm str}$ obtained by the inverse spectral theorem of de Branges \cite[Theorem~40]{dB} for
the generating function $\widetilde E/A(0)$.
Let $x$ be the parameter in trace normalization, with range $[0,b)$ ($0<b\le\infty$), and
write $\widehat H(x)$ for the Hamiltonian with respect to this parameter. For the
corresponding solution $(\widehat A(x,z),\widehat B(x,z))$, we have 
\[
 (\widehat A(0,z),\widehat B(0,z))
 =\frac{1}{A(0)p(z)}(A(z),B(z)).
\]
Set $S=\diag(1,-1)$ and consider
\[
 \partial_x\widehat U(x,z)J
 =z\widehat U(x,z)S\widehat H(x)S,
 \qquad \widehat U(0,z)=I_2
\]
as the defining equation of the fundamental matrix $\widehat U$.
By \eqref{eq_103} and the defining equation of $\widehat U$, the derivative with
respect to $x$ of the product $\widehat U(x,z)\,{}^t(\widehat B(x,z),\widehat A(x,z))$ is $0$. Hence, by
$\widehat U(0,z)=I_2$,
\[
 \begin{pmatrix}\widehat B(0,z)\\\widehat A(0,z)\end{pmatrix}
 =
 \widehat U(x,z)
 \begin{pmatrix}\widehat B(x,z)\\\widehat A(x,z)\end{pmatrix}.
\]
Taking the initial condition into account and using a linear fractional transformation of
the form \eqref{eq_209}, we obtain
\[
 Q_\xi(z)=\frac{\widehat B(0,z)}{\widehat A(0,z)}
 =\widehat U(x,z)\cdot\frac{\widehat B(x,z)}{\widehat A(x,z)}.
\]
Since $\widehat A(x,z)-i\widehat B(x,z)$ is a Hermite--Biehler function, $\widehat B(x,z)/\widehat A(x,z)$ is a Nevanlinna
function.

If $b=\infty$, then for every $x>0$, both $Q_\xi(z)$ and the value at $z$ of the Weyl
function corresponding to $S\widehat H S$ belong to the Weyl disk determined by
$\widehat U(x,z)$. Hence, by the property of shrinking Weyl disks described in
Section~\ref{section_2_4}, the Weyl function corresponding to $S\widehat H S$ coincides
with $Q_\xi$.

If $b<\infty$, the integrability of $\widehat H$ implies that $\widehat A(x,z)$ and $\widehat B(x,z)$ converge
locally uniformly to entire functions $\widehat A(b,z)$ and $\widehat B(b,z)$ as $x\uparrow b$. Since the
reproducing kernel tends to zero at the endpoint by \cite[Theorem~40 (5)]{dB}, 
$\widehat A(b,z)$ and $\widehat B(b,z)$
are linearly dependent. By \eqref{eq_103} and the initial condition, $\widehat A(b,0)=1$ and
$\widehat B(b,0)=0$, so $\widehat B(b,z)\equiv0$.
In this case, extend $S\widehat H S$ by setting it equal to $\diag(0,1)$ on $[b,\infty)$. The
Weyl function of the Hamiltonian $\diag(0,1)$ on a half-line is $0$. Thus the formula relating
Weyl functions in Section~\ref{section_2_4} shows that the Weyl function corresponding to
this extension is $\widehat U(b,z)\cdot0=Q_\xi(z)$.

In both cases, the Weyl functions coincide, and 
$S\widehat H S$ agrees almost everywhere with $H_{\rm tr}$ in \eqref{eq_215} 
by \cite[Theorem~1]{Win95}. 
Since $H_{\rm tr}$ is positive definite almost everywhere, 
the case $b<\infty$ cannot occur. 
Moreover, we have $\widehat H=SH_{\rm tr}S=H_{\rm tr}$, since $H_{\rm tr}$ is diagonal.  
Finally, using the inverse change of variable in \eqref{eq_215}, we obtain $H_{\rm str}=H$
with determinant normalization. Equations \eqref{eq_110} and \eqref{eq_111} now give
\eqref{eq_123}.
\end{proof}

Under RH, for $a>0$, $\Bs_a$ is a de Branges space, whereas $\W_a$ in \eqref{eq_120} is not
a de Branges subspace of $\Hs(E)$. 
Indeed, writing $\widetilde K_t$ for the reproducing kernel of $\Hs(E_t/p)$, we obtain
\[
 \partial_t\widetilde K_t(x,x)
 =-\frac1\pi\left(
 \gamma(t)^{-1}|C_t(x)/p(x)|^2
 +\gamma(t)|D_t(x)/p(x)|^2
 \right)<0
 \quad\text{a.e.}
\]
for real $x$ from \eqref{eq_113} and \eqref{eq_114}. 
Hence, the reproducing kernel of $\W_a/p$ satisfies 
$K_{\W_a/p}(x,x) =\widetilde K_0(x,x)-\widetilde K_a(x,x)>0$ for every $x\in\R$ 
by the additivity of reproducing kernels under the orthogonal decomposition
\eqref{eq_303}. 
Thus $\W_a/p$ has no common
real zeros. If $\W_a/p$ were a de Branges subspace,
then it would be comparable with $\V_a/p$ by Lemma~\ref{lem_401}. 
It is impossible because both spaces are nonzero and orthogonal to each other.

\subsection{Complementary limits}
\label{section_4_2}
Using the common factor $p$ defined in \eqref{eq_115}, we symmetrize the Hadamard product
to obtain
\begin{equation}\label{eq_402}
 A(z)=A(0)p(z)A_\infty(z),\qquad
 A_\infty(z)=\prod_{\gamma>0}\left(1-\frac{z^2}{\gamma^2}\right).
\end{equation}
This product is taken over the distinct positive zeros and converges locally uniformly. 
On the other hand, we have 
\begin{equation}\label{eq_403}
 \begin{gathered}
 \ell_a\nearrow\ell_\infty=\frac{\xi''(1/2)}{\xi(1/2)}
 =\sum_{\gamma\in\Gamma}\frac{m_\gamma}{\gamma^2}<\infty,
 \quad m_a\ge\frac{a^2}{\ell_\infty}\to\infty,\\
 B_a/m_a\to zA_\infty
 \end{gathered}
\end{equation}
(\cite[Proposition~8.1, Theorem~8.2]{vierz}). The last convergence is locally uniform on $\C$.
The limit of \eqref{eq_125} is $A_\infty$ in \eqref{eq_402}.
For $a>0$, set $\Delta_a:=\ell_\infty-\ell_a$. By Proposition~\ref{prop_302} and
\eqref{eq_213},
\begin{equation}\label{eq_404}
 \Delta_a=\|k_a\|^2=\int_a^\infty\frac{\dd t}{\gamma(t)}.
\end{equation}
Below, using \eqref{eq_403} and \eqref{eq_404}, we show that $B_aD_a$ in
\eqref{eq_207} converges locally uniformly to $0$ on $\C$ as $a\to\infty$, and
determine the limits of $C_a$ and $D_a$.
Furthermore, to derive equivalent conditions for RH in Section~\ref{section_6}, we use the
limits of $C_a$ and $D_a$ to determine the limit of the complementary kernel $K_a$.

\begin{theorem}\label{thm_404}
Under RH, \eqref{eq_124} holds locally uniformly on $\C$ as $a\to\infty$. 
In particular, $C_a$ satisfies $C_a\to\xi(1/2)$ under SC.  
Moreover, we have
 \begin{equation}\label{eq_405}
  K_a(w,z)\longrightarrow0
 \end{equation}
locally uniformly on $\C^2$ as $a\to\infty$.
\end{theorem}
\begin{proof}
Use the notation of Section~\ref{section_3}, and denote the Hilbert--Schmidt norm by
$\|\cdot\|_{\rm HS}$. By Proposition~\ref{prop_302} and \eqref{eq_404},
\[
 \|P_a^\perp XP_a\|_{\rm HS}^2
 =\|k_a\otimes j_a\|_{\rm HS}^2
 =\|k_a\|^2\|j_a\|^2=m_a\Delta_a.
\]
Furthermore, the global inverse operator $X$ in \eqref{eq_304} is Hilbert--Schmidt.
For an orthonormal basis $\{e_n\}$ of $L^2(\mu_\xi)$, 
we have $\|P_a^\perp Xe_n\|\to0$, 
since $P_a^\perp$ converges strongly to $0$. 
Moreover, $\|P_a^\perp Xe_n\|^2\le\|Xe_n\|^2$ and 
$\sum_n\|Xe_n\|^2=\|X\|_{\rm HS}^2<\infty$.
Then the dominated convergence theorem gives
\[
 \|P_a^\perp X\|_{\rm HS}^2
 =\sum_n\|P_a^\perp Xe_n\|^2\to0.
\]
Therefore $m_a\Delta_a=\|P_a^\perp XP_a\|_{\rm HS}^2
 \le\|P_a^\perp X\|_{\rm HS}^2\to0$. 
Also, we have $\|X_{a,\perp}\|\to0$ 
for $X_{a,\perp}$ in \eqref{eq_306} 
by Lemma~\ref{lem_203}. 
Hence, for every compact subset $K\subset\C$, we have
$\|(I-zX_{a,\perp})^{-1}\|\le2$ uniformly for $z\in K$
when $a$ is sufficiently large. 
Combining this with \eqref{eq_312} and \eqref{eq_404} gives
$|\Omega_a(z)|\le2|z|\|k_a\|^2=2|z|\Delta_a$ $(z\in K)$. Thus we have established
\begin{equation}\label{eq_406}
 m_a\Delta_a\to0,\qquad
 \Omega_a(z)=O_K(\Delta_a)\quad(z\in K).
\end{equation}

Now \eqref{eq_207} and \eqref{eq_312} give
\begin{equation}\label{eq_407}
 C_a=\frac{A}{A_a-B_a\Omega_a},\qquad
 D_a=\Omega_a C_a.
\end{equation}
By \eqref{eq_403}, $B_a/m_a$ converges locally uniformly on $\C$ to $zA_\infty(z)$.
Hence, \eqref{eq_406} gives
\[
 B_a(z)\Omega_a(z)
 =\frac{B_a(z)}{m_a}\,m_a\Omega_a(z)
 =O_K(m_a\Delta_a)~\to~0
\]
on any compact set $K\subset\C$. 
Combining this with \eqref{eq_125} and \eqref{eq_402}, we obtain
\begin{equation}\label{eq_408}
 A_a(z)-B_a(z)\Omega_a(z)
 ~\to~A_\infty(z)
\end{equation}
locally uniformly on $\C$.

Since the zeros of $A_\infty$ are precisely the points of $\Gamma$,
\eqref{eq_407} and \eqref{eq_408} give
\[
 C_a(z)\longrightarrow
 \frac{A(z)}{A_\infty(z)}=A(0)p(z)
\]
locally uniformly on $\C\setminus\Gamma$. 
Here, for an arbitrary compact set $K\subset\C$, choose $R>0$ so that $K\subset\{z:|z|<R\}$
and $\{z:|z|=R\}\cap\Gamma=\emptyset$. Since $C_a$ and $p$ are entire, the maximum modulus
principle gives
\[
 \sup_{z\in K}|C_a(z)-A(0)p(z)|
 \le
 \max_{|z|=R}|C_a(z)-A(0)p(z)|
 ~\to~0.
\]
Thus $C_a\to A(0)p$ holds locally uniformly on $\C$. 
Moreover, 
$\Omega_a\to0$ holds locally uniformly on $\C$ 
by $\Delta_a\to0$ and \eqref{eq_406}. 
Hence, $D_a\to0$ also holds locally uniformly on $\C$ 
by the second identity in \eqref{eq_407}.

Finally, we may write \eqref{eq_113} as
\[
 K_a(w,z)=\frac1\pi\left(
 C_a(\bar w)\frac{D_a(z)-D_a(\bar w)}{z-\bar w}
 -
 D_a(\bar w)\frac{C_a(z)-C_a(\bar w)}{z-\bar w}
 \right), 
\]
since $C_a$ and $D_a$ are real entire functions. 
Locally uniform convergence of entire functions implies locally uniform convergence of their
divided differences. 
Thus $C_a\to A(0)p$ and $D_a\to0$ imply \eqref{eq_405} locally
uniformly on $\C^2$.
\end{proof}

\begin{corollary}
Under RH, the coefficient $\gamma$ in \eqref{eq_111} and the complementary
kernel $K_a$ in \eqref{eq_113} satisfy
\begin{equation}\label{eq_409}
 K_a(0,0)=\frac{A(0)^2}{\pi}
 \int_a^\infty\frac{\dd t}{\gamma(t)},\qquad
 \frac{1}{\gamma(a)}
 =-\frac{\pi}{A(0)^2}\partial_a K_a(0,0)
\end{equation}
for all $a\ge0$ and for almost every $a>0$, respectively.
\end{corollary}
\begin{proof}
For $a>0$, it follows from \eqref{eq_113}, \eqref{eq_312}, and $C_a(0)=A(0)$ that
$K_a(0,0)=A(0)^2\Omega_a'(0)/\pi=A(0)^2\|k_a\|^2/\pi$. Hence \eqref{eq_404} gives
\eqref{eq_409}. For $a=0$, the first identity follows from $K_0=K_E$ and
$Q_\xi'(0)=\ell_\infty$ (see \eqref{eq_305}).
\end{proof}

\subsection{Comparison of chains of spaces}\label{section_4_3}

Set $\Theta:=E^\sharp/E$. Removing the factor of common real zeros does not change this ratio,
which is a meromorphic inner function on $\Hp$. 
Set $\mathcal K(\Theta):=H^2(\Hp)\ominus\Theta H^2(\Hp)=\Hs(E)/E$ 
(\cite[Section 2, Lemma 5.1]{cjm}).

Write $\mathcal F$ for the Fourier transform in \cite[(2.2), Section 2.2]{aif}
and $K_\Theta$ for the antilinear isometric involution on $L^2(\R)$
defined by $\mathcal F K_\Theta h=\Theta(\mathcal Fh)^\sharp$,
where $f^\sharp(x)=\overline{f(x)}$ for almost every $x\in\R$
when $f\in L^2(\R)$. Following that paper, we set
\begin{equation}\label{eq_410}
 V_t:=L^2(t,\infty)\cap K_\Theta L^2(t,\infty).
\end{equation}
This agrees with $V(t)$ in \cite[(5.1), (5.2)]{cjm}. 
Below, we compare $V_t$ and 
$\Hs_W(t):=\{[\psi]:\psi\in V_t\}$ of that paper with the spaces constructed here. 
First, we characterize the orthogonal complement of $\M_a$ in terms of distributions.

\begin{proposition} \label{prop_406}
Let $a\ge0$. For the measure $\mu_\xi$ in \eqref{eq_117}, define the tempered distribution
associated with $f\in L^2(\mu_\xi)$ by
 \[
 S_f(t):=\sum_{\gamma\in\Gamma}m_\gamma f(\gamma)e^{-i\gamma t}.
 \]
Then, for $\M_a$ in \eqref{eq_118}, $f\in\M_a^\perp$ and $S_f|_{(-a,a)}=0$ are equivalent.
\end{proposition}
\begin{proof}
The pairing of a Schwartz function with the tempered distribution $S_f$ converges absolutely
and is continuous by the Cauchy--Schwarz inequality and $\sum m_\gamma/(1+\gamma^2)<\infty$.
For $u\in C_c^\infty(-a,a)$, we have $\ip{f}{\widehat u|_\Gamma}=\langle S_f,\overline
u\rangle$. When $a>0$, this identity and approximation by elements of the form core imply that
$f\in\M_a^\perp$ and $S_f|_{(-a,a)}=0$ are equivalent. When $a=0$, we have $\M_0=\{0\}$ and
$(-a,a)=\emptyset$, so both conditions hold trivially.
\end{proof}

Using Lemma~\ref{lem_204} and Proposition~\ref{prop_406}, we clarify the relation between
$\V_a$ in \eqref{eq_120} and $V_a$ in \eqref{eq_410}.

\begin{theorem}\label{thm_407}
Under RH, for $a\ge0$, the function $E_a$ in \eqref{eq_112} and the spaces $\V_a$ in
\eqref{eq_120} and $V_a$ in \eqref{eq_410} satisfy
 \begin{equation}\label{eq_411}
  E\mathcal F(V_a)=\V_a=\Hs(E_a).
 \end{equation}
We equip the left-hand side with the norm given by $\|F/E\|_{L^2(\R)}$. In particular, the
parameter $t$ in \cite{aif} and our parameter $a$ correspond to each other via $t=a$.
\end{theorem}
\begin{proof}

Since $a\ge0$, we have $V_a\subset V_0$ by \eqref{eq_410}, 
and we obtain $E\mathcal F(V_a)\subset\Hs(E)$ 
since $\mathcal F(V_0)=\mathcal K(\Theta)$. 
Now, using $\mathcal T$ in
\eqref{eq_119}, represent an arbitrary $F\in\Hs(E)$ as $F=\mathcal T f$ ($f\in L^2(\mu_\xi)$)
and set $h=F/E$. We have $h\in\mathcal K(\Theta)$ and $\Theta h^\sharp=F^\sharp/E$. 
Thus,  a necessary and sufficient
condition for $F\in E\mathcal F(V_a)$ is
\begin{equation}\label{eq_412}
 h\in e^{iaz}H^2(\Hp),\qquad F^\sharp/E\in e^{iaz}H^2(\Hp)
\end{equation}
by \eqref{eq_410} and the Paley--Wiener theorem for Hardy spaces. 

To relate the distribution $S_f$ in Proposition~\ref{prop_406} to \eqref{eq_412}, we set
\[
 v_f(t)=\sum_{\gamma\in\Gamma}
 m_\gamma f(\gamma)\frac{e^{-i\gamma t}-1}{\gamma}.
\]
Since $\sum m_\gamma |f(\gamma)|/|\gamma|<\infty$, the series converges absolutely and
uniformly, and $v_f$ is bounded and continuous, with $v_f(0)=0$. In the sense of
distributions, $iv_f'=S_f$. Hence, 
the condition $f\in\M_a^\perp$ is equivalent to the vanishing of $v_f$ on $(-a,a)$ 
by Proposition~\ref{prop_406}.

On the other hand, $h=F/E$ satisfies
 \begin{equation}\label{eq_413}
 h(z)=\frac{z}{\sqrt\pi(1-iQ_\xi(z))}\int_0^\infty v_f(t)e^{izt}\dd t 
 \end{equation}
by \eqref{eq_119} and termwise integration. 
Indeed, $z\int_0^\infty (e^{-i\gamma t}-1)e^{izt}\dd t/\gamma=i/(z-\gamma)$. By
$\Im(Q_\xi)>0$, we have $|(1-iQ_\xi)^{-1}|\le1$. If $v_f(t)=0$ ($0<t<a$), then for $y=\Im
z>0$,
 \[
 |h(z)|\le\frac{\|v_f\|_\infty}{\sqrt\pi}\frac{|z|}{y}e^{-ay}.
 \]
Since $h\in H^2$, its inverse Fourier transform is supported in $[0,\infty)$. Applying
Lemma~\ref{lem_204} shows that its support is contained in $[a,\infty)$.

Conversely, suppose $h\in e^{iaz}H^2$. Then $|h(x+iy)|\ll y^{-1/2}e^{-ay}$. From the
regularized representation $Q_\xi(z)=z\sum m_\gamma/[\gamma(\gamma-z)]$ of
\eqref{eq_301},
 \[
 |Q_\xi(z)|\le\ell_\infty |z|(1+|z|/y).
 \]
Here $\ell_\infty$ is defined by \eqref{eq_305}. 
Thus $(1-iQ_\xi)h$ decays like $e^{-ay}$ apart from a polynomial factor for $y\ge1$. 
It is the Fourier--Laplace transform of $i(\mathbf1_{(0,\infty)}v_f)'/\sqrt\pi$ by \eqref{eq_413}. 
Hence the distribution is supported in
$[a,\infty)$, again by Lemma~\ref{lem_204}. Consequently, $v_f$ is constant on $(0,a)$ and
is zero there by continuity and $v_f(0)=0$.

Apply the same argument to $F^\sharp=-\mathcal T\bar f$. Since $v_{\bar
f}(t)=\overline{v_f(-t)}$, the second condition in \eqref{eq_412} is equivalent to the
vanishing of $v_f$ on $(-a,0)$. Thus \eqref{eq_412} and $f\in\M_a^\perp$ are equivalent.
Both norms are induced by the norm of $\Hs(E)$. Moreover, for $F=E\mathcal F\psi$ ($\psi\in
V_a$), Plancherel's identity gives $\|F\|_{\Hs(E)}^2=2\pi\|\psi\|_{L^2(\R)}^2$. 
By Theorem~\ref{thm_304}, we also have $\V_a=\Hs(E_a)$.
This proves \eqref{eq_411}.
\end{proof}
\begin{corollary}\label{cor_408}
Under RH, $E\mathcal F(V(a))=\V_a$ also holds for $V(a)$ in \cite{cjm} with the same
convention for the norm as in \eqref{eq_411}. Moreover, for $\M_a$,
\[
 \Hs_W(a)\simeq\M_a^\perp\subset L^2(\mu_\xi)
\]
is an isometric isomorphism when $\Hs_W(a)$ is equipped with the norm determined by $Q_W$.
\end{corollary}
\begin{proof}
The first equality follows from $V(a)=V_a$ and Theorem~\ref{thm_407}. Denote the sampling map
in \cite[Lemmas 5.3, 5.4, Theorems 1.1, 5.5]{cjm} by $S$. For $\psi\in V(0)$, we have
$S[\psi]=\widehat\psi|_\Gamma$ and $\|E\widehat\psi\|_{\Hs(E)}^2=\pi\|[\psi]\|_W^2$. By
\eqref{eq_119} and $E=A+iA'$, 
we have $(\mathcal T f/E)(\gamma)=f(\gamma)/\sqrt\pi$ for every $\gamma\in\Gamma$. 
Hence $E\widehat\psi=\sqrt\pi\,\mathcal T S[\psi]$. Indeed,
writing $E\widehat\psi=\mathcal T f$, we obtain $f=\sqrt\pi S[\psi]$ from the sample values.
As $\psi\in V(a)$ varies, $E\widehat\psi$ ranges over all of $\V_a$, so $S$ maps $\Hs_W(a)$
isometrically onto $\M_a^\perp$.
\end{proof}

\begin{remark}{\rm 
The following corrections are necessary in \cite{cjm}.
In the proof of Lemma 5.4, for $\phi=\psi'$, the formula is given as
$\widehat\phi(\lambda)/\lambda=i\widehat\psi(\lambda)$. However, with the convention for the
Fourier transform in (1.1) of that paper, we have
$\widehat\phi(\lambda)/\lambda=-i\widehat\psi(\lambda)$, and $-i\widehat\phi_n(\gamma)/\gamma$
immediately following it should be replaced by $+i\widehat\phi_n(\gamma)/\gamma$.
Also, the factor $i$ in (1.5) of that paper should be replaced by $-i$, and the definition
$\mathfrak S_t(z):=\mathfrak S_{-t}(z)$ for negative $t$ after (1.6) should be replaced by
$\mathfrak P_t(z):=\overline{\mathfrak P_{-t}(\bar z)}$. The quantity $P_t(z)$ in (3.2) should
be defined by that equation for all real $t$, and the definition $P_t(z):=P_{-t}(z)$ for
negative $t$ should be deleted.
The term $\pi$ on the right-hand side of the inequality at the beginning of the proof of
Theorem 4.2 should be replaced by $4\pi$.
}\end{remark}

\section{Partition of the spectrum}\label{section_5}

As in Section~\ref{section_4}, we assume RH throughout this section. We use the orthogonal
decomposition \eqref{eq_310} of 
the global inverse operator $X$ to compare the sum of
the numbers of zeros of $A_a$ and $C_a$ with the number of zeros of $A$. 
Unless otherwise stated, we assume $0<a<\infty$.

\subsection{Compressed operators and the zeros of $C_a$}
\label{section_5_1}

By \eqref{eq_304}, the positive eigenvalues of $X$ are $1/\gamma_n$, and each
eigenspace is one-dimensional.
By \cite[Theorem 3.3]{wolf}, $X_{a,0}$ coincides with the inverse of the self-adjoint
extension with phase $\pi$ of the local differentiation operator. Together with
\eqref{eq_210}, this shows that $X_{a,0}$ is injective and that its nonzero
eigenvalues are the reciprocals of the zeros of $A_a$ and are all simple.
Moreover, no eigenspace is orthogonal to $j_a$ in \eqref{eq_306}. Indeed, if
$A_a(\lambda)=0$, then $J_a(\lambda,\cdot)$ is an eigenvector, 
and we have $J_a(0,\lambda)=B_a(\lambda)/\lambda\ne0$ by \eqref{eq_205}.

In general, a cyclic vector for a bounded operator $S$ is a vector $v$ such that the closed
linear span of $\{S^n v:n\ge0\}$ is the whole space.
\begin{proposition}\label{prop_501}
The vector $k_a$ defined by \eqref{eq_306} is a cyclic vector for $X_{a,\perp}$, and
$\ker X_{a,\perp}=\{0\}$. The nonzero eigenvalues of $X_{a,0}$ and $X_{a,\perp}$ are all
simple and symmetric about zero, and both operators have infinitely many positive and
infinitely many negative eigenvalues.
\end{proposition}
\begin{proof}
For $X$ and $g_0$ in \eqref{eq_304} and \eqref{eq_305}, the vector $g_0$ is cyclic
for $X$. Indeed, each nonzero eigenvalue of $X$ is isolated, and the projection of $g_0$ onto
its eigenspace is nonzero. 
For each nonzero eigenvalue $\lambda$, the indicator function
$\mathbf{1}_{\{\lambda\}}$ of $\{\lambda\}$ is continuous on
$\sigma(X)$ with respect to the subspace topology inherited from $\R$.
By the Weierstrass approximation theorem, it can be approximated
uniformly by a sequence of polynomials $p_j$. Hence
\[
 \|p_j(X)g_0-\mathbf{1}_{\{\lambda\}}(X)g_0\|
 \le \sup_{t\in\sigma(X)}
 |p_j(t)-\mathbf{1}_{\{\lambda\}}(t)|\,\|g_0\|
 \to0.
\]
Since each $p_j(X)g_0$ belongs to the linear span of $\{X^ng_0:n\ge0\}$, the orthogonal
projection of $g_0$ onto the eigenspace of each nonzero eigenvalue belongs to its closed
linear span. Since functions that are nonzero at only finitely many points are dense in
$L^2(\mu_\xi)$, $g_0$ is a cyclic vector for $X$.

Let $\mathcal L$ be the closed linear span of $\{X_{a,\perp}^nk_a:n\ge0\}$ in $\M_a^\perp$.
Then $\M_a^\perp\ominus\mathcal L$ is orthogonal to $k_a$ and invariant under $X_{a,\perp}$.
By \eqref{eq_310}, this subspace is also invariant under $X$ and orthogonal to $g_0$.
Since $X$ is self-adjoint, $\M_a^\perp\ominus\mathcal L$ is orthogonal to every $X^ng_0$
($n\ge0$). Since $g_0$ is cyclic for $X$, we obtain $\M_a^\perp\ominus\mathcal L=\{0\}$. Thus
$k_a$ is cyclic for $X_{a,\perp}$, and every eigenspace of $X_{a,\perp}$ for a nonzero
eigenvalue is one-dimensional.

We prove that $\ker X_{a,\perp}=\{0\}$. Suppose that $v\in\ker X_{a,\perp}$. Then
$Xv=\ip{v}{k_a}j_a$. If the coefficient is zero, the injectivity of $X$ gives $v=0$. If it is
nonzero, we have $v(\gamma)=\ip{v}{k_a}B_a(\gamma)$ by \eqref{eq_205}, 
and hence $B_a|_\Gamma\in L^2(\mu_\xi)$. 
For any $\epsilon>0$, set $0<\delta<\epsilon$ and consider
 \[
 B_a(w)\frac{\sin(\delta w)}{\delta w}=J_a(0,w)\frac{\sin(\delta w)}\delta.
 \]
This function has exponential type at most $a+\delta$ and satisfies the integrability
condition in \eqref{eq_202}. 
Hence, it belongs to $\Bs_{a+\epsilon}$ by the Paley--Wiener theorem.
As $\delta\downarrow0$, 
 it converges to $B_a|_\Gamma$ in $L^2(\mu_\xi)$ 
by $|\sin(\delta\gamma)/(\delta\gamma)|\le1$ and Lebesgue's dominated convergence theorem.
Closedness and right-continuity of the chain (Lemma~\ref{lem_203}) give
$v\in\bigcap_{\epsilon>0}\M_{a+\epsilon}=\M_a$. Hence $v=0$.

Finally, we prove the assertions about the eigenvalues. The reflection $Rf(\gamma)=f(-\gamma)$
commutes with $P_a$ and satisfies $RXR=-X$. Thus the spectra of $X_{a,0}$ and $X_{a,\perp}$
are symmetric about zero. 
Next, we show that both $X_{a,0}$ and $X_{a,\perp}$ have infinitely
many nonzero eigenvalues. By Proposition~\ref{prop_202}, $A_a$ has infinitely many
zeros. The orthonormal basis of $\Bs_a$ described in Section~\ref{section_2_3}
therefore shows that $\Bs_a$ is infinite-dimensional. Hence $\M_a$ is also
infinite-dimensional. Moreover, for any $n\ge1$, choose $a<b_1<\cdots<b_n$. Since
$\M_a\subsetneq\M_{b_1}\subsetneq\cdots\subsetneq\M_{b_n}$, we have $\dim\M_a^\perp\ge n$.
Thus $\M_a^\perp$ is infinite-dimensional as well. 
Compactness, injectivity, and symmetry of the spectra show that 
both $X_{a,0}$ and $X_{a,\perp}$ have infinitely many positive and infinitely many negative eigenvalues.
\end{proof}

In addition to $\widetilde C_a$ in \eqref{eq_116}, we set
\[
 \widetilde A:=A/p,\quad \widetilde B:=B/p,\quad \widetilde D_a:=D_a/p.
\]
The functions $\widetilde A$ and $\widetilde B$ have no common zeros, and neither do
$\widetilde C_a$ and $\widetilde D_a$. 
However, $\widetilde B\ne-\widetilde A'$ unless SC holds.

\begin{proposition}\label{prop_502}
The function $\widetilde C_a$ has only real simple zeros and does not
vanish at the origin. Its zeros are precisely the poles of the Weyl function $\Omega_a$
in \eqref{eq_312}, and their reciprocals are precisely the nonzero eigenvalues of
$X_{a,\perp}$ in \eqref{eq_306}.
\end{proposition}
\begin{proof}
Let $\eta_j$ be the nonzero eigenvalues of $X_{a,\perp}$, let $e_j$ be the corresponding
normalized eigenvectors, and set $\omega_j=|\ip{k_a}{e_j}|^2$. By
Proposition~\ref{prop_501}, $k_a$ is cyclic for $X_{a,\perp}$, so $\omega_j>0$. The
spectral representation of the Weyl function in \eqref{eq_312} is
 \begin{equation}\label{eq_501}
 \Omega_a(z)=\frac{\widetilde D_a(z)}{\widetilde C_a(z)}
 =z\sum_j\frac{\omega_j}{1-z\eta_j}.
 \end{equation}
The sum converges absolutely and uniformly on compact sets avoiding the poles, 
since $\sum_j\omega_j=\|k_a\|^2<\infty$ and $\eta_j\to0$.  
Thus the poles of $\Omega_a$ are precisely
$z=1/\eta_j$, and all are simple with residues $-\omega_j/\eta_j^2\ne0$. On the other hand,
$\widetilde C_a$ and $\widetilde D_a$ have no common zeros, so the zeros of $\widetilde C_a$
coincide with the poles of $\Omega_a$, including their orders. Hence $\widetilde C_a$ has only
real simple zeros, and their reciprocals are precisely the nonzero eigenvalues of
$X_{a,\perp}$. Moreover, $\widetilde C_a(0)=A(0)\ne0$.
\end{proof}

\subsection{Comparison of zero-counting functions}

To compare the zero-counting functions of the entire functions $A$, $A_a$, and $C_a$, we use
\eqref{eq_216} in Section~\ref{section_2_5}.
In addition to the zero-counting functions \eqref{eq_109} and \eqref{eq_121},
we define
\begin{equation}\label{eq_502}
 \widetilde N_{\rm comp}(a,T):=
 \#\{n:0<\mu_n(a)\le T\},\qquad
 N_\xi^{\rm dist}(T):=
 \#\{n:0<\gamma_n\le T\}.
\end{equation}
We also denote the counting function for the positive zeros of the common factor $p$ by
\[
 N_p(T):=\sum_{\gamma\in\Gamma\cap(0,T]}(m_\gamma-1).
\]

\begin{theorem} \label{thm_503}
Under RH, for every finite $a\ge0$ and every $T>0$, the zero-counting functions in
\eqref{eq_109} and \eqref{eq_502} satisfy
 \begin{equation}\label{eq_503}
 N_\xi^{\rm dist}(T)=N_{\rm loc}(a,T)+\widetilde N_{\rm comp}(a,T)+\varepsilon(a,T),\qquad |\varepsilon(a,T)|\le1.
 \end{equation}
Counting with multiplicities, \eqref{eq_126} also holds with the same
$\varepsilon(a,T)$. We have $\varepsilon(a,T)\in\{-1,0,1\}$, and the estimate is uniform in
$(a,T)$.
\end{theorem}
\begin{proof}
To prove \eqref{eq_503}, we compare the eigenvalue counting functions of $X$ and
$Y_a:=X_{a,0}\oplus X_{a,\perp}$. By \eqref{eq_306} and \eqref{eq_310}, $X-Y_a$
acts nontrivially only on $\operatorname{span}\{j_a,k_a\}$. 
For $a>0$, we have $j_a\ne0$ ($\|j_a\|^2=m_a>0$) and $k_a\ne0$ (Proposition~\ref{prop_303}). 
With respect to the orthonormal basis obtained by normalizing these vectors, 
the matrix of the restriction is
 \[
 \begin{pmatrix}0&\kappa_a\\\kappa_a&0\end{pmatrix},\qquad
 \kappa_a=\|j_a\|\|k_a\|.
 \]
Hence the nonzero eigenvalues are $\pm\kappa_a$, and both the positive and the negative
indices of inertia equal one. 
Therefore, for every $t>0$ we have $|n_{\ge t}(X)-n_{\ge t}(Y_a)|\le1$ by \eqref{eq_216}, 
where $n_{\ge t}$ is the function defined in
Section~\ref{section_2_5} that counts eigenvalues greater than or equal to $t$ with
multiplicities. 
Setting $t=1/T$, we see that $0<x\le T$ is equivalent to $1/x\ge t$. 
Thus, 
we have $n_{\ge t}(X)=N_\xi^{\rm dist}(T)$, $n_{\ge t}(X_{a,0})=N_{\rm loc}(a,T)$, 
and $n_{\ge t}(X_{a,\perp})=\widetilde N_{\rm comp}(a,T)$ 
by the
characterization of the eigenvalues of $X$ and $X_{a,0}$ at the beginning of
Section~\ref{section_5_1} and by Proposition~\ref{prop_502}. 
Since $Y_a=X_{a,0}\oplus X_{a,\perp}$, we
obtain $n_{\ge t}(Y_a)=N_{\rm loc}(a,T)+\widetilde N_{\rm comp}(a,T)$. Hence the estimate
above for the difference of the eigenvalue counting functions of $X$ and $Y_a$ proves
\eqref{eq_503}. When $a=0$, the formula holds with $\varepsilon(0,T)=0$.

We have $N_\xi=N_\xi^{\rm dist}+N_p$, 
and $N_{\rm comp}=\widetilde N_{\rm comp}+N_p$ by $C_a=p\widetilde C_a$. 
These equalities remain valid for coincident zeros because their orders
add. Thus we obtain \eqref{eq_126}.
\end{proof}
This proof includes the case where the endpoint $T$ is a zero. The same estimate holds if all
the counting functions use the convention $(0,T)$. The convention of counting zeros at the
endpoint with half weight gives the average of the two conventions; the absolute value of the
error is again at most one allowing half-integers.

\subsection{Motion and crossings of zeros}

Here we use the differential equations \eqref{eq_114} and \eqref{eq_206}
to show that the positive zeros of $\widetilde C_a$ and $A_a$ move monotonically
as $a$ varies. Then, 
we determine where the zeros of the two functions cross and in what order 
using Theorem~\ref{thm_503}.

\begin{theorem} \label{thm_504}
Consider the positive zeros $\lambda_n(a)$, $\mu_k(a)$, and $\gamma_n$ introduced in
Sections~\ref{section_1_2} and \ref{section_1_3}. For every $n,k\ge1$, $\lambda_n(a)$ is
strictly decreasing on $(0,\infty)$, whereas $\mu_k(a)$ is strictly increasing; both are
locally absolutely continuous. At the endpoints,
 \begin{align*}
 \lambda_n(0+)=+\infty, \quad 
 \lambda_n(\infty)=\gamma_n, \qquad 
 \mu_k(0+)=\gamma_k, \quad \mu_k(\infty)&=+\infty.
 \end{align*}
Consequently, for each pair $(n,k)$, there exists a unique $a_{n,k}\in(0,\infty)$ satisfying
\eqref{eq_127}, and \eqref{eq_128} holds. Moreover, there are exactly $s$
crossings in the $s$-th gap $(\gamma_s,\gamma_{s+1})$, and the values of $a$ at which they
occur satisfy \eqref{eq_129}. At each crossing $a=a_{n,k}$, as the height $T$ passes
through $T_{n,k}$, the error $\varepsilon(a,T)$ in \eqref{eq_503} jumps from $+1$
to $-1$. In particular, the uniform error bound $1$ in Theorem~\ref{thm_503} is optimal.
\end{theorem}
\begin{proof}
By Lemma~\ref{lem_203}, $P_aXP_a$ and $P_a^\perp XP_a^\perp$ are continuous in
operator norm. Their nonzero eigenvalues coincide with those of $X_{a,0}$ and $X_{a,\perp}$ in
\eqref{eq_306}, respectively. Thus the min--max principle shows that each positive
eigenvalue varies continuously, as does the zero given by its reciprocal.

We use the differential equations \eqref{eq_114} and \eqref{eq_206} to show that the
zeros are locally absolutely continuous and to derive formulas for their derivatives. Dividing
both sides of \eqref{eq_112} by $p$ gives ${}^t(\widetilde D_a,\widetilde C_a)
=U_a^{-1}\,{}^t(\widetilde B,\widetilde A)$. By the integral equation for the fundamental
matrix $U_a$ and by $\gamma+\gamma^{-1}\in L^1(I)$, on any compact interval
$I\subset(0,\infty)$ the changes in $A_a$, $B_a$, $\widetilde C_a$, and $\widetilde D_a$ from
$a$ to $b$ ($a<b$, $a,b\in I$) are bounded by a constant times
$\int_a^b(\gamma+\gamma^{-1})\dd t$, uniformly on any compact set in the $z$-plane. By
Cauchy's integral formula, the derivatives of these entire functions with respect to $z$ are
also continuous.

Near any $a_0>0$, in a small neighborhood of the corresponding simple zero, $|\partial_z A_a|$
or $|\partial_z\widetilde C_a|$ is bounded below by a positive constant.
Take $a<b$ in a sufficiently small neighborhood of $a_0$.
By continuity of the zeros and the mean value theorem for real functions,
we obtain
\[
 |\lambda_n(b)-\lambda_n(a)|
 \ll |A_a(\lambda_n(b))-A_b(\lambda_n(b))|
 \ll \int_a^b(\gamma(t)+\gamma(t)^{-1})\dd t.
\]
The argument for the zeros of $\widetilde C_a$ is the same. Since $\gamma+\gamma^{-1}$ is
locally integrable, the functions $\lambda_n(a)$ and $\mu_k(a)$ are locally absolutely
continuous.
Moreover, we have 
\[
 \lim_{h\to0}\frac1h\int_a^{a+h}f(t)\dd t=f(a)
 \qquad(f=\gamma,\gamma^{-1})
\]
for almost every $a$ by the Lebesgue differentiation theorem. 
Together with continuity of the solutions of the integral equations, this implies that the
difference quotients of $A_a(z), B_a(z), \widetilde C_a(z), \widetilde D_a(z)$ with respect to
$a$ converge to the right-hand sides of their respective differential equations, uniformly on
every compact set in the $z$-plane. Hence the formula for implicit differentiation holds for
almost every $a$. 

Writing $\lambda=\lambda_n(a)$ and $\mu=\mu_k(a)$ for simplicity, 
we obtain
\begin{align}
 \lambda_n'(a)=\lambda\gamma(a)^{-1}\frac{B_a(\lambda)}{A_a'(\lambda)},
 \qquad
 \mu_k'(a)=-\mu\gamma(a)\frac{\widetilde D_a(\mu)}
 {\widetilde C_a'(\mu)}.
 \label{eq_504}
\end{align}
On the other hand, the diagonal values of the local reproducing kernel \eqref{eq_205} give
$-B_a(\lambda)A_a'(\lambda)=J_a(\lambda,\lambda)>0$. 
Also, at $\mu$ the diagonal value of the
reproducing kernel of $\widetilde C_a-i\widetilde D_a$ is $-\widetilde D_a(\mu)\widetilde
C_a'(\mu)/\pi>0$, since the evaluation functional is nonzero 
after the removal of the common real zeros. 
Hence the right-hand sides of \eqref{eq_504} are negative and positive,
respectively. Since $\gamma>0$ a.e. and each zero varies absolutely continuously on compact
intervals, integration over $[a,b]$ for any $0<a<b$ proves strict monotonicity.

For the global inverse operator $X$ in \eqref{eq_304}, Lemma~\ref{lem_203}
gives convergence in operator norm: as $a\downarrow0$, $P_aXP_a\to0$ and $P_a^\perp
XP_a^\perp\to X$, and as $a\to\infty$, $P_aXP_a\to X$ and $P_a^\perp XP_a^\perp\to0$. List the
positive eigenvalues of $P_aXP_a$ and $P_a^\perp XP_a^\perp$ in decreasing order. By the
min--max principle, each eigenvalue converges to the corresponding positive eigenvalue of $X$
when the operator tends to $X$, and to $0$ when the operator tends to $0$. Taking reciprocals
gives the four endpoint limits of $\lambda_n(a)$ and $\mu_k(a)$. Therefore
$\lambda_n(a)-\mu_k(a)$ is continuous and strictly decreasing, tends to $+\infty$ as
$a\downarrow0$ and to $-\infty$ as $a\to\infty$, and hence has a unique zero $a_{n,k}$.

At a crossing $a=a_{n,k}$, we have $A_a(T_{n,k})=\widetilde C_a(T_{n,k})=0$. Dividing both
sides of \eqref{eq_207} by the factor $p$ in \eqref{eq_115} gives
$\widetilde A=A_a\widetilde C_a-B_a\widetilde D_a$.
Evaluating this identity at $T_{n,k}$ gives
$\widetilde A(T_{n,k})=-B_a(T_{n,k})\widetilde D_a(T_{n,k})\ne0$.
Thus $T_{n,k}$ is not a zero of $A$. 

Set $s=n+k-1$. The quantity $N_{\rm loc}(a,T)+\widetilde N_{\rm comp}(a,T)$ is $s-1$
immediately below $T=T_{n,k}$ and $s+1$ immediately above it. On the other hand, $N_\xi^{\rm
dist}(T)$ is constant near $T_{n,k}$, and  its differences from
$s-1$ and $s+1$ must both have absolute value at most one by Theorem~\ref{thm_503}. 
Thus $N_\xi^{\rm dist}(T_{n,k})=s$,
which proves \eqref{eq_128}. Moreover, $\varepsilon(a,T)$ in \eqref{eq_503}
jumps from $+1$ to $-1$ as $T$ passes through $T_{n,k}$. The contributions from the zeros of
the common factor $p$ cancel when we take the difference between $N_{\rm comp}(a,T)$ and
$N_\xi(T)$.

Hence the crossings in the $s$-th gap are precisely those for which $n+k=s+1$.
For each such pair $(n,k)$, the zeros $\lambda_n(a)$ and $\mu_k(a)$ cross exactly once in
that gap. Let $n<s$ and $k=s+1-n$. 
At $a=a_{n,k}$, we have 
 \[
 \lambda_{n+1}(a_{n,k})>\lambda_n(a_{n,k})
 =\mu_k(a_{n,k})>\mu_{k-1}(a_{n,k}).
 \]
Thus the zero of the strictly decreasing function $\lambda_{n+1}-\mu_{k-1}$ occurs after
$a_{n,k}$, which yields \eqref{eq_129}.

Finally, taking $a=a_{1,1}$, we see that $\varepsilon(a,T)$ takes the values $+1,-1$ on either
side of $T_{1,1}$. Hence the uniform error bound $1$ is optimal.
\end{proof}

Combining Theorem~\ref{thm_503} and Proposition~\ref{prop_202} with the
Riemann--von Mangoldt formula for $N_\xi(T)$ yields the following corollary.

\begin{corollary}\label{cor_505}
Under RH, for fixed $a>0$, the zero-counting functions in \eqref{eq_121} and
\eqref{eq_502} satisfy the following formulas:
 \begin{align}
 \widetilde N_{\rm comp}(a,T)&=N_\xi^{\rm dist}(T)-\frac a\pi T+o_a(T),\label{eq_505}\\
 N_{\rm comp}(a,T)&=N_\xi(T)-\frac a\pi T+o_a(T)\notag\\
 &=\frac{T}{2\pi}\log\frac{T}{2\pi}-\frac{1+2a}{2\pi}T+o_a(T).\label{eq_506}
 \end{align}
\end{corollary}

\section{The finite critical point}\label{section_6}

Except in Corollary~\ref{cor_604}, we assume throughout this section that RH is false. In
particular, $0<\as<\infty$.

\subsection{Extension at the critical point}

We have $\lambda_{\as}=0$ by the continuity and monotonicity of $\lambda_a$. 
Set
\begin{equation}\label{eq_601}
 \mathcal N_*:=\ker\Aop_{\as},\qquad
 d_*:=\dim\mathcal N_*\in\mathbb N.
\end{equation}
By the extension theorem of Kre\u\i n--Langer (\cite[Theorem~5.1, Corollary~5.2]{KL}), a screw
function $h$ on a finite interval $(-2a,2a)$ has an extension $\widetilde h$ to all of $\R$.
If $h(0)=0$, any extension can be written as
\begin{equation}\label{eq_602}
 \widetilde h(t)=i\beta t+\int_\R
 \left(e^{it\lambda}-1-\frac{it\lambda}{1+\lambda^2}\right)
 \frac{\dd\mu(\lambda)}{\lambda^2},
 \qquad \beta\in\R,
\end{equation}
where the spectral measure $\mu$ is nonnegative and satisfies $\int_\R
(1+\lambda^2)^{-1}\dd\mu(\lambda)<\infty$, and the value of the integrand at the origin is
taken to be $-t^2/2$.

The function $g$ in Section~\ref{section_1_4} is a screw function on $(-2a,2a)$ for
$0<a<\as$ (\cite[Proposition~5.3]{vierz}). Since any finite set of points $|t_j|<\as$
satisfies $|t_j|<a$ for some $a<\as$, $g$ is also a screw function on $(-2\as,2\as)$. We can
therefore apply the extension theorem above. For the spectral measure $\mu$ of any extension,
the distributional identity $-g''=W$ gives
\begin{equation}\label{eq_603}
 Q_W^{\as}(u,v)=\int_\R\widehat u(\lambda)\overline{\widehat v(\lambda)}\dd\mu(\lambda)
 \qquad(u,v\in \Dform{\as}).
\end{equation}
For test functions in $C_c^\infty(-\as,\as)$, this follows from the integral representation
of the screw function. For general $u,v\in\Dform{\as}$, it follows by approximation, since
this space of test functions is a form core. In this approximation we identify the limit by
locally uniform convergence of the Fourier transforms and convergence in $L^2(\mu)$.

\begin{proposition} \label{prop_601}
The extension $g_*$ at the critical point $a=a_*$ in Section~\ref{section_1_4} is unique,
and its spectral measure $\mu_*$ is a symmetric discrete measure. Write $\Lambda_*$ for the
support of $\mu_*$. Then, for $\mathcal N_*$ and $d_*$ in \eqref{eq_601}, 
there exists a real
entire function $F_*$ such that the following holds:
 \begin{equation}\label{eq_604}
 \widehat{\mathcal N_*}=\{PF_*:P\in\C[z],\ \deg P<d_*\}.
 \end{equation}
Moreover, all zeros of $F_*$ are real and simple, 
and its set of zeros is exactly $\Lambda_*$.
\end{proposition}
\begin{proof}
Choose $0\ne u\in\mathcal N_*$. By \eqref{eq_603}, the support of the spectral
measure $\mu$ of any extension is contained in the set $Z$ of real zeros of $\widehat u$. For
any $\lambda\in Z$, let $m$ denote the order of the zero of $\widehat u$ at $\lambda$, and set
$V(z)=\widehat u(z)/(z-\lambda)^m$. The function $V$ has exponential type at most $\as$ and
satisfies the integrability condition in \eqref{eq_202}. By the Paley--Wiener theorem,
there exists $v\in\Dform{\as}$ such that $V=\widehat v$.
Since $V(\lambda)\ne0$ and $V$ vanishes on $Z\setminus\{\lambda\}$, \eqref{eq_603}
gives $\mu(\{\lambda\})=Q_W^{\as}(v,v)/|V(\lambda)|^2$. As $\lambda\in Z$ was arbitrary, $\mu$
is uniquely determined. Furthermore, $\beta$ in \eqref{eq_602} is uniquely determined
because the extension agrees with $g$ on $(-2\as,2\as)$. Hence the extension $g_*$ of $g$ to
all of $\R$ is unique.
Since $g$ is real and even and the extension is unique, $g_*$ is also real and even, and
$\mu_*$ is symmetric.

By \eqref{eq_603}, $\widehat{\mathcal N_*}$ consists of all functions in the Fourier
image of $\Dform{\as}$ that vanish on $\Lambda_*$. Fix $\zeta_0\in\C\setminus\R$. Since
$\dim\widehat{\mathcal N_*}=d_*$, there exists a nonzero $F\in\widehat{\mathcal N_*}$
satisfying the $d_*-1$ conditions $F^{(j)}(\zeta_0)=0$ ($0\le j\le d_*-2$). On the other hand,
if a nonzero $F\in\widehat{\mathcal N_*}$ has a zero of order $m$ at $\zeta_0$, then the
functions $F(z)/(z-\zeta_0)^j$ ($0\le j\le m$) all belong to $\widehat{\mathcal N_*}$ and are
linearly independent. Hence $m+1\le d_*$. Thus the largest possible order of vanishing at
$\zeta_0$ of a nonzero element of $\widehat{\mathcal N_*}$ is $d_*-1$. 
We take the order to be $0$ if it does not vanish at $\zeta_0$. 

For $F\in\widehat{\mathcal N_*}$ attaining this largest order, set
$F_*(z):=F(z)/(z-\zeta_0)^{d_*-1}$. The functions $F_*,(z-\zeta_0)F_*$, $\ldots$,
$(z-\zeta_0)^{d_*-1}F_*$ are $d_*$ linearly independent elements of $\widehat{\mathcal N_*}$
and hence form a basis of $\widehat{\mathcal N_*}$. Thus \eqref{eq_604} holds.

Suppose that $F_*$ has a zero $\eta$ outside $\Lambda_*$ or a multiple zero at a point $\eta$
in $\Lambda_*$. Then $F_*(z)/(z-\eta)$ also belongs to $\widehat{\mathcal N_*}$, contrary to
\eqref{eq_604}. Hence the zeros of $F_*$ are exactly the points of $\Lambda_*$, and all are
simple.
Moreover, there exists a
polynomial $P$ satisfying $F_*^\sharp=PF_*$ by \eqref{eq_604}, 
since $F_*^\sharp\in\widehat{\mathcal N_*}$. Applying $\sharp$ again to both sides gives
$P^\sharp P=1$, so $P$ is a constant of modulus $1$. Hence, multiplying $F_*$ by a suitable
constant of modulus one, we may take $F_*$ to be a real entire function.
\end{proof}

Next, we prove the divergence of $J_a(z,z)$ as
$a\uparrow\as$ using $F_*$ in Proposition~\ref{prop_601}. 
From this we derive the divergence of $L_a$ in \eqref{eq_214} and the
convergence of $q_a$. For this purpose, we first recall the relation between $q_a$ and $q_*$.

For $0<a<\as$, we have $\lambda_a>0$, and the spectral measures of
the extensions of $g$ from $(-2a,2a)$ to $\R$ corresponding to
phases $0$ and $\pi$ in \cite[Proposition~5.3]{vierz} assign
different values to $\{0\}$. 
Hence we can apply \cite[Theorems~5.4, 5.6]{KL}. By these theorems and
\cite[Propositions~5.4, 5.5]{vierz}, $q_a(z)$ and $q_*(z)$ belong to the same Weyl disk
described in Section~\ref{section_2_4} for each $z\in\Hp$.

\begin{proposition} \label{prop_602}
For $\Lambda_*$ in Proposition~\ref{prop_601} and $J_a$ in \eqref{eq_204}, we have 
 \begin{equation}\label{eq_605}
 J_a(z,z)\nearrow+\infty\quad(z\notin\Lambda_*)
 \end{equation}
as $a\uparrow\as$. 
Moreover, $L_a\to\infty$, and $q_a\to q_*$ holds locally uniformly on $\Hp$ 
for $q_a$ in \eqref{eq_208} and $q_*$ in
\eqref{eq_130}.
\end{proposition}
\begin{proof}
The function $J_a(z,z)$ is nondecreasing by the inclusions of $\Bs_a$. Let $F_*=\widehat u_*$
and $u_*\in\mathcal N_*$. Approximating $u_*$ by elements $u_n$ of the form core
$C_c^\infty(-\as,\as)$ gives $Q_W^{\as}(u_n,u_n)\to0$ and $\widehat u_n(z)\to F_*(z)$. 
Choose $a_n\uparrow\as$ so that $\supp u_n\subset(-a_n,a_n)$. Then
$Q_W^{a_n}(u_n,u_n)=Q_W^{\as}(u_n,u_n)$. 
For $z\notin\Lambda_*$, we have $F_*(z)\ne0$. 
The variational formula for the reproducing kernel gives
\[
 J_{a_n}(z,z)\ge
 \frac{|\widehat u_n(z)|^2}{Q_W^{a_n}(u_n,u_n)}
 \longrightarrow+\infty.
\]
The monotonicity of $J_a(z,z)$ in $a$ then implies \eqref{eq_605}.

Next, we prove $L_a\to\infty$. Since $\Lambda_*\subset\R$, 
we have $J_a(i,i)\to\infty$ by \eqref{eq_605}. 
On the other hand, the integral equation corresponding to
\eqref{eq_110} gives $\|U_a(z)\|\le e^{|z|L_a}$.
Combining this with \eqref{eq_205}, we obtain
\[
 J_a(i,i)\le |A_a(i)||B_a(i)|
 \le\|U_a(i)\|^2\le e^{2L_a}.
\]
Hence $L_a\to\infty$.

By the properties of Weyl disks described in Section~\ref{section_2_4}, $q_*$ and $q_a$
belong to the same Weyl disk for each $z\in\Hp$, and the disk shrinks to a point as
$L_a\to\infty$. Thus $q_a(z)\to q_*(z)$ for each $z\in\Hp$. The Cayley transforms of $q_a$
form a family of holomorphic functions on $\Hp$ bounded in modulus by one. 
By Montel's theorem and pointwise convergence, 
they converge locally uniformly to the Cayley transform of $q_*$.
Since $q_*$ is finite on $\Hp$, 
the inverse Cayley transform shows that $q_a\to q_*$ also 
holds locally uniformly on $\Hp$.
\end{proof}

\subsection{Divergence of the complementary kernel}

To study the behavior of the complementary kernel $K_a(z,z)$ as $a\uparrow\as$, 
we express
$C_a$ and $D_a$ in terms of $q_a$. 
For $0<a<\as$, set
\begin{equation}\label{eq_606}
 R_a(z):=B(z)-q_a(z)A(z),\qquad
 R_*(z):=B(z)-q_*(z)A(z).
\end{equation}
The functions $R_a$ and $R_*$ are holomorphic on $\Hp$, and 
$R_a\to R_*$ holds locally uniformly on $\Hp$ as $a\uparrow\as$ by Proposition~\ref{prop_602}. 
Moreover, we have
\begin{equation}\label{eq_607}
 D_a=A_aR_a,\qquad C_a=A/A_a+B_aR_a
\end{equation}
on $\Hp$
regardless of whether RH holds 
by $\det U_a=1$, \eqref{eq_112}, and \eqref{eq_208}, 
since $A_a$ has no zeros on $\Hp$. 
We use these representations and Proposition~\ref{prop_602} to prove the following result.

\begin{theorem}\label{thm_603}
If RH is false, \eqref{eq_131} holds locally uniformly on $\Hp$ as $a\uparrow\as$. For
$R_*$ defined by \eqref{eq_606}, we have $R_*\not\equiv0$, and $Z_*=\{z\in\Hp:R_*(z)=0\}$ is a
discrete set. Moreover, \eqref{eq_132} holds locally uniformly on $\Hp\setminus Z_*$.
\end{theorem}
\begin{proof}
If $R_*\equiv0$, then $A'=-q_*A$. Since $q_*$ is holomorphic on $\Hp$, the
nontrivial solution $A$ of this equation has no zeros on $\Hp$. As $A$ is a real entire
function, RH would follow, a contradiction. Hence $R_*$ is not identically zero.
Let $y=\Im(z)>0$. By \eqref{eq_607},
 \[
 \overline{C_a(z)}D_a(z)=\overline{A(z)}\frac{A_a(z)}{\overline{A_a(z)}}R_a(z)
                  +\overline{B_a(z)}A_a(z)|R_a(z)|^2.
 \]
Using the identity $\Im(\overline{A_a(z)}B_a(z))=yJ_a(z,z)$ 
from \eqref{eq_205}, we obtain
 \begin{equation}\label{eq_608}
 K_a(z,z)=\frac{\Im\bigl(\overline{A(z)}\,\frac{A_a(z)}{\overline{A_a(z)}}R_a(z)\bigr)}{\pi\Im z}
                  -\frac{J_a(z,z)}\pi|R_a(z)|^2.
 \end{equation}

The first term in \eqref{eq_608} remains uniformly
bounded on every compact subset of $\Hp$ as $a\uparrow\as$, 
since $R_a\to R_*$ locally uniformly by Proposition~\ref{prop_602} and
$|A_a(z)/\overline{A_a(z)}|=1$.

On the other hand, $J_a(z,z)\to\infty$ in \eqref{eq_605} holds uniformly on every compact
subset of $\Hp$ because $J_a(z,z)$ is monotone in $a$ and continuous in $z$. Indeed, given a
compact set $K\subset\Hp$ and $M>0$, for each $z\in K$ choose $a$ so that $J_a(z,z)>M$. By
continuity of $J_a(z,z)$, this inequality also holds in a neighborhood of $z$. 
Choose a finite
cover from these neighborhoods. Taking the maximum of the corresponding $a$ and using
monotonicity of $J_a(z,z)$ in $a$, we obtain $J_a(z,z)>M$ on $K$ for $a$ sufficiently close to
$\as$. Thus, dividing both sides of \eqref{eq_608} by $J_a(z,z)$ and using locally
uniform convergence of $R_a\to R_*$, we obtain \eqref{eq_131}.

Furthermore, $|R_*|$ has a positive lower bound on every compact subset of $\Hp\setminus Z_*$.
Hence \eqref{eq_131} and the uniform divergence of $J_a(z,z)$ imply
$K_a(z,z)\to-\infty$ uniformly. Also, since $\pi\Im(z)\,|K_a(z,z)|\le |C_a(z)D_a(z)|$, we have
$|C_a(z)D_a(z)|\to\infty$ uniformly. This proves \eqref{eq_132}.
\end{proof}

\begin{corollary}\label{cor_604}
The three conditions stated in Main Theorem IV are equivalent.
\end{corollary}
\begin{proof}
Under RH, $\as=\infty$, and Theorem~\ref{thm_404} gives \eqref{eq_124} locally uniformly
on $\C$, which implies (2). Taking $w=z$ in \eqref{eq_405} of the same theorem gives
(3).
Conversely, if RH is false, then $\as<\infty$, and 
$\Hp\setminus Z_*$ is nonempty by Theorem~\ref{thm_603}. 
For every $z\in\Hp\setminus Z_*$, we also have \eqref{eq_132}
as $a\uparrow\as$. In particular, since $|C_a(z)D_a(z)|\to\infty$,
$C_a(z)$ and $D_a(z)$ cannot both converge to finite values, and (2) fails.
Since $K_a(z,z)\to-\infty$, (3) fails as well.
Thus (1), (2), and (3) are equivalent. 
\end{proof}

\section{Some properties of the Hamiltonian}\label{section_7}

\subsection{Monotonicity}

We study whether the coefficient $\gamma(a)$ of the Hamiltonian is monotone by considering the
convexity of $m_a$ in \eqref{eq_213}. 
First, we obtain the following result for sufficiently small $a>0$ without assuming RH. 
\begin{proposition}\label{prop_701}
We do not assume RH. For sufficiently small $a>0$, the function $m_a$ in \eqref{eq_213} is
smooth, and we may take $\gamma(a)=m_a'$. Moreover, we have 
 \[
  m_a\sim\frac{2a}{\log(1/a)},\qquad
  \gamma(a)\sim\frac{2}{\log(1/a)},\qquad
  \gamma'(a)\sim\frac{2}{a(\log(1/a))^2}
 \]
as $a\downarrow0$. 
In particular, 
$m_a$ is strictly convex and $\gamma(a)$ is
strictly increasing for sufficiently small $a>0$. 
\end{proposition}
\begin{proof}
The quantity $\lambda_a$ in Section~\ref{section_1_2} is positive for sufficiently small
$a>0$, and we may assume $2a<\log2$. Define $V_a:L^2(-a,a)\to L^2(-1,1)$ by $(V_au)(x)=\sqrt
a\,u(ax)$ and set $\mathcal T_a=V_a\Aop_aV_a^{-1}$. In the proof of \cite[Lemma~6.4,
(6.11)]{vierz}, the cutoff width $\varepsilon$ can be fixed independently of $a$, and in this
range the translation terms corresponding to prime powers are zero. Thus, setting
$L=\log(1/a)$,  we can write
\begin{equation}\label{eq_701}
 \mathcal T_a=LI+T_0+R_a,\qquad
 (R_av)(x)=-a\int_{-1}^1\rho_0(a|x-y|)v(y)\dd y
\end{equation}
for every sufficiently small $a>0$, 
where $T_0$ is a self-adjoint operator bounded from below and independent of $a$, and
\[
 \rho_0(r)=\frac{e^{-r/2}}{1-e^{-2r}}-2\cosh(r/2)-\frac1{2r}
 \quad(r>0),\qquad \rho_0(0)=-7/4.
\]
Since $R_a$ is a bounded self-adjoint operator, 
the domains of $\mathcal T_a$ and $T_0$ coincide. 
Moreover, $\rho_0$ extends analytically from the right to a neighborhood of the origin.
It follows that $a\mapsto R_a$ is of class $C^\infty$ in operator norm and that
\[
 \|R_a\|=O(a),\qquad
 \|\partial_a R_a\|+\|\partial_a^2R_a\|=O(1).
\]
Let $e=1\in L^2(-1,1)$ and $v_a=\mathcal T_a^{-1}e$. Since $T_0$ is self-adjoint and bounded
from below, the spectral theorem shows that $L(LI+T_0)^{-1}$ converges strongly to $I$.
Moreover, we have $\|\mathcal T_a^{-1}\|=O(L^{-1})$ by \eqref{eq_701}. 
Hence the resolvent identity and $\|R_a\|=O(a)$ give
\[
 L\|\mathcal T_a^{-1}-(LI+T_0)^{-1}\|
 \le L\|\mathcal T_a^{-1}\|\|R_a\|\|(LI+T_0)^{-1}\|
 =O(a/L)\to0.
\]
Consequently, $Lv_a\to e$ in $L^2(-1,1)$.

In what follows, the inner product and norm are those of this $L^2$ space. By
\eqref{eq_204} and \eqref{eq_213}, $m_a=a\ip{v_a}{e}$, so we obtain $m_a\sim 2a/L$.
In \eqref{eq_701}, the domain of $\mathcal T_a$ is independent of $a$, and $LI+R_a$
is of class $C^\infty$ in operator norm. The resolvent identity thus shows that
$a\mapsto\mathcal T_a^{-1}$ is also of class $C^\infty$ in operator norm. Using
$\partial_av_a=-\mathcal T_a^{-1}(\partial_a\mathcal T_a)v_a$, we obtain
\[
 m_a'=\ip{v_a}{e}+\|v_a\|^2-a\ip{(\partial_a R_a)v_a}{v_a}
 \sim 2/L.
\]
Moreover, setting $S_a=\partial_a\mathcal T_a=-a^{-1}I+\partial_aR_a$, we obtain
\begin{align*}
 m_a''={}&2a\ip{\mathcal T_a^{-1}S_av_a}{S_av_a}
       +a^{-1}\|v_a\|^2
       -\ip{(2\partial_aR_a+a\partial_a^2R_a)v_a}{v_a}.
\end{align*}
The first term is $O(a^{-1}L^{-3})$, the third is $O(L^{-2})$, and the second is asymptotic to
$2/(aL^2)$. Hence $m_a''\sim 2/(aL^2)>0$.

By \eqref{eq_111} and \eqref{eq_213}, $\gamma(a)=m_a'$ a.e., so we can choose the smooth
function $m_a'$ as $\gamma$. Then $\gamma'(a)=m_a''$, and for sufficiently small $a>0$,
$m_a''>0$. Thus $m_a$ is strictly convex and $\gamma$ is strictly increasing.
\end{proof}

One can also choose $\gamma$ to be positive and continuous on $(0,\as)$, 
but we leave the proof to another paper.
Here we only state the following conjecture.
\medskip

\noindent\textbf{Conjecture.}
Under RH, this continuous choice of $\gamma$ is nondecreasing on $(0,\infty)$.
Equivalently, $m_a$ is convex on $[0,\infty)$.
\medskip

The equivalence follows from the relation $m_a=\int_0^a\gamma(t)\dd t$ in \eqref{eq_213}.

\subsection{Growth}\label{section_7_2}
In this subsection we assume RH and use the notation of Proposition~\ref{prop_302} and of
\eqref{eq_213}, \eqref{eq_403}, and \eqref{eq_404}.
\begin{theorem}\label{thm_702}
Under RH, for $m_a$ in \eqref{eq_213} and $\Delta_a$ in \eqref{eq_404}, there exists a
constant $C>0$ such that 
 \begin{equation}\label{eq_702}
  0<\Delta_a\le\exp(-2\pi e^{2a}+Ca),\qquad
  m_a\ge\exp(2\pi e^{2a}-Ca)
 \end{equation}
for all sufficiently large $a$. 
\end{theorem}
\begin{proof}
Fix $Y>0$ and set $c(a)=C_a(iY)$ and $d(a)=D_a(iY)/i$. By
parity and the fact that the functions in Theorem~\ref{thm_201} are real entire functions,
$c$ and $d$ are real-valued. By Proposition~\ref{prop_303}, 
$c$ does not vanish, 
and $c(0)=\xi(1/2+Y)>0$ by the product representation of $A$ under RH and by $A(0)>0$.  
Absolute continuity therefore gives $c(a)>0$. 
For $X_{a,\perp}$ and $k_a$ in \eqref{eq_306} and the reflection $R$ 
used in the proof of Proposition~\ref{prop_501}, 
we have $RX_{a,\perp}R=-X_{a,\perp}$ and $Rk_a=-k_a$. Hence, by \eqref{eq_312},
\begin{equation}\label{eq_703}
 \frac{d(a)}{c(a)}
 =Y\ip{(I+Y^2X_{a,\perp}^2)^{-1}k_a}{k_a}
 \ge\frac{Y\Delta_a}{1+Y^2\|X\|^2}>0.
\end{equation}
Indeed, we have
$(I-iYX_{a,\perp})^{-1}=(I+iYX_{a,\perp})(I+Y^2X_{a,\perp}^2)^{-1}$.
By reflection symmetry, the odd part of this operator makes no
contribution to the inner product. 
Since $X_{a,\perp}$ is self-adjoint and $\|X_{a,\perp}\|\le\|X\|$, the spectral
theorem gives the operator inequality
\[
 (I+Y^2X_{a,\perp}^2)^{-1}
 \ge \frac{1}{1+Y^2\|X\|^2}I.
\]
Together with $\|k_a\|^2=\Delta_a$, this proves the inequality in \eqref{eq_703}. The
strict positivity $\Delta_a>0$ follows from its integral representation and $\gamma^{-1}>0$
a.e.

On the other hand, \eqref{eq_114} gives, a.e.,
 \[
 c'=-Y\gamma d,\qquad d'=-Y\gamma^{-1}c,
 \qquad (cd)'=-Y(\gamma d^2+\gamma^{-1}c^2)\le-2Ycd,
 \]
where a prime denotes differentiation with respect to $a$. 
By the absolute continuity of $c$ and $d$, $e^{2aY}c(a)d(a)$ is nonincreasing, and we obtain $c(a)d(a)\le
c(0)d(0)e^{-2aY}=\xi(1/2+Y)\xi'(1/2+Y)e^{-2aY}$. Here $\xi'$ on the right-hand side denotes
differentiation with respect to $s$. 
Moreover, we have $c(a)\ge A(0)p(iY)>0$ by $c'\le0$ a.e. and Theorem~\ref{thm_404}. 
Combining this with \eqref{eq_703},  we
obtain
 \begin{equation}\label{eq_704}
  \displaystyle
  \Delta_a\le\frac{1+Y^2\|X\|^2}{Y A(0)^2p(iY)^2}
  \xi(1/2+Y)\xi'(1/2+Y)e^{-2aY}
 \end{equation}
for every $a,Y>0$. 
Here $p$ is the factor accounting for the common real zeros, as defined in
\eqref{eq_115}, and $p(iY)\ge1$.

Next, we estimate the right-hand side of \eqref{eq_704} and obtain an upper bound for
$\Delta_a$ by choosing $Y$ in terms of $a$. Put $s=1/2+Y$. By Stirling's formula and
$\zeta(s)=1+O(2^{-s})$ and $\zeta'(s)=O(2^{-s})$,
 \begin{align*}
  \log\xi(s)=\frac{Y}{2}\log\frac{Y}{2\pi}-\frac{Y}{2}+O(\log Y), 
\qquad 
  \frac{\xi'(s)}{\xi(s)}=\frac12\log\frac{Y}{2\pi}+O(Y^{-1})
 \end{align*}
($Y\to\infty$). Hence $\log(\xi(s)\xi'(s))=Y\log(Y/(2\pi))-Y+O(\log Y)$. Using these estimates
and taking logarithms in \eqref{eq_704}, we obtain, for $Y\ge Y_0$,
 \[
 \log\Delta_a\le Y\log\frac{Y}{2\pi}-Y-2aY-2\log p(iY)+O(\log Y), 
 \]
where the implied constant is independent of $a,Y$. 
Choose $Y=2\pi e^{2a}$ to minimize the main 
part on the right-hand side that is independent of $p$. Then
 \begin{equation}\label{eq_705}
  \log\Delta_a\le -2\pi e^{2a}-2\log p(2\pi i e^{2a})+O(a).
 \end{equation}
By $p(iY)\ge1$, the first estimate in \eqref{eq_702} follows.

Finally, we use the upper bound for $\Delta_a$ to derive a lower bound for $m_a$. By
\eqref{eq_213} and \eqref{eq_404}, the Cauchy--Schwarz inequality gives
 \[
 h^2\le(m_a-m_{a-h})(\Delta_{a-h}-\Delta_a)
 \le m_a\Delta_{a-h}
 \]
for $0<h<a$. 
Taking $h=e^{-2a}$, we have $e^{2(a-h)}=e^{2a}+O(1)$ and $2\log h=-4a$.
The first estimate in \eqref{eq_702} therefore gives
$\log m_a\ge2\pi e^{2a}-O(a)$.
\end{proof}
The exponent $2$ and the constant $2\pi$ in \eqref{eq_705} arise from the balance
between the growth of $\xi(1/2+Y)\xi'(1/2+Y)$ on the right-hand side of \eqref{eq_704}
and the decay of the exponential factor $e^{-2aY}$.

The upper bound for $\Delta_a$ in Theorem~\ref{thm_702} also tells us about the growth of
the coefficient $\gamma(a)$ of the Hamiltonian. 
Since $\gamma$ and $\gamma^{-1}$ are locally integrable, 
$\log\gamma$ is also locally integrable, and Jensen's inequality gives
\[
 \frac1h\int_a^{a+h}\log\gamma(b)\dd b
 \ge-\log\left(\frac1h\int_a^{a+h}\gamma(b)^{-1}\dd b\right)
 \ge\log\frac{h}{\Delta_a}
\]
for $h>0$. Taking $h=e^{-2a}$, we have 
\begin{equation}\label{eq_706}
 e^{2a}\int_a^{a+e^{-2a}}\log\gamma(b)\dd b\ge 2\pi e^{2a}-O(a)
\end{equation}
by Theorem~\ref{thm_702}. 
If we assume the conjecture in the preceding subsection that $\gamma(a)$ is nondecreasing,
we can turn such a lower bound on an average into a pointwise lower bound. Indeed, taking
$h=e^{-2a}$, we have $\log\gamma(a)\ge h^{-1}\int_{a-h}^a\log\gamma(b)\dd b
\ge\log(h/\Delta_{a-h})$, and Theorem~\ref{thm_702} gives $\log\gamma(a)\ge 2\pi
e^{2a}-O(a)$.
\medskip

In view of the lower bounds above, we also ask how large $\log\gamma(a)$ can be. In
particular, we consider whether
\begin{equation}\label{eq_707}
 \log\gamma(a)\asymp e^{2a}\qquad(a\to\infty)
\end{equation}
holds. If $\log\gamma$ were sufficiently smooth, setting $\mathcal C_a=\gamma^{-1/2}C_a$,
$\mathcal D_a=\gamma^{1/2}D_a$, and $\mu=(1/2)\partial_a\log\gamma$ would turn the system of
differential equations \eqref{eq_114} into the Dirac system
\[
 \partial_a\mathcal C_a=-\mu\mathcal C_a+z\mathcal D_a,\qquad
 \partial_a\mathcal D_a=\mu\mathcal D_a-z\mathcal C_a,
\]
with potentials $\mu^2\mp\mu'$ in the Schr\"odinger equations. In Burnol's model of the
Hankel transform (\cite[Theorem 13 and the text immediately following it]{Burnol}), the
coefficient of the Dirac system in the independent variable $u=\log b$ is $2e^u$, and the
corresponding coefficient of the Hamiltonian is $\exp(4e^u)$ up to a constant factor. The
model $\mu(a)=c e^{2a}$ ($c>0$) reduces, via $u=2a+\log c$, to the Morse potential $(1/4)
e^{2u}\pm (1/2) e^u$ (with eigenvalue $z^2/4$) studied by Lagarias \cite[Theorem
3.2]{LagariasMorse}. By the eigenvalue counting formula in that paper, the main term for the
count of positive $z\le T$ in the Dirichlet problem with a fixed left endpoint is $T\log
T/(2\pi)$. These models motivate the expectation of the exponent $2$ in \eqref{eq_707}
but do not give an upper bound for our Hamiltonian. At present, we are not sure whether
$\log\gamma(a)$ also admits an upper bound of the same order.

\section{Visualization through numerical experiments}\label{section_8}

In this section, we use numerical experiments to visualize the motion of the positive zeros of
$A_a$ and $C_a$ and the variation of $C_a$ and $D_a$ on the real line as $a$ increases.

\subsection{Method of computation}\label{section_8_1}

We use a method based on restricting the local Weil quadratic form to finite-dimensional
spaces (\cite[Section~6]{wolf}). Divide $[-a,a]$ into $M$ equal subintervals $I_j$ ($1\le j\le
M$), and use
\begin{equation}\label{eq_801}
 \begin{gathered}
 |I_j|^{-1/2}\mathbf{1}_{I_j}
 \qquad (1\le j\le M),\\
 \chi_n(t)=\frac{(-1)^n}{\sqrt{2a}}e^{i\pi nt/a}
 \mathbf{1}_{[-a,a]}(t)
 \qquad (|n|\le N).
 \end{gathered}
\end{equation}
as the two types of bases. Every element of either basis belongs to $\Dform{a}$. We compute
the Gram matrix for each basis using \eqref{eq_201} and the explicit formula for $g$
(\cite[(1.3)]{elf}).

To compute the fundamental matrix \eqref{eq_108}, it suffices to approximate the
functions appearing in \eqref{eq_204}:
\[
 u=\Aop_a^{-1}1,\qquad v=\Aop_a^{-1}e^{-t}.
\]
In the finite-dimensional space spanned by each basis, we approximate $u$ and $v$ by solving a
system of linear equations with the Gram matrix as its coefficient matrix. Set
$\alpha=\widehat v(0)=J_a(i,0)$, and write $v_e$ and $v_o$ for the even and odd parts of $v$,
respectively. By \eqref{eq_205}, the entries of the second row of the fundamental matrix
are
\[
 \begin{aligned}
 A_a(z)&=\frac{2}{\alpha}\int_0^a
 \bigl(v_e(t)\cos(zt)+zv_o(t)\sin(zt)\bigr)\dd t,\\
 B_a(z)&=2z\int_0^a u(t)\cos(zt)\dd t.
 \end{aligned}
\]
To determine the entries of the first row of the fundamental matrix $U_a$, set
\[
 d_z(t)=-g(t)+z\int_0^t\sin(z(t-s))g(s)\dd s.
\]
Using the spectral measure $\mu_{a,\theta}$ corresponding to phase $\theta$ in
\cite[Propositions~5.3--5.5]{vierz} and its Weyl function
$q_\theta(z)=z\int_{\R}(\lambda^2-z^2)^{-1}
\dd\mu_{a,\theta}(\lambda)$ ($\theta=0,\pi$), we obtain
\[
 d_z(t)=\int_\R\frac{\cos(zt)-\cos(\lambda t)}{\lambda^2-z^2}
                \dd\mu_{a,\theta}(\lambda)\qquad(0\le t\le a).
\]
The function $A_a$ vanishes on $\supp\mu_{a,\pi}$, and $\widehat u$ vanishes on
$\supp\mu_{a,0}\setminus\{0\}$. Moreover, $\mu_{a,0}(\{0\})=m_a^{-1}$. Combining these facts with $U_{a,12}=A_a q_\pi$ and $U_{a,11}=-B_a q_0$, we obtain
\begin{equation}\label{eq_802}
 \begin{aligned}
 U_{a,11}(z)&=1-2z^2\int_0^a u(t)d_z(t)\dd t,\\
 U_{a,12}(z)&=\frac{2z}{\alpha}\int_0^a
       \bigl(v_e(t)d_z(t)-v_o(t)d_z'(t)\bigr)\dd t.
 \end{aligned}
\end{equation}
Here $d_z'$ denotes differentiation with respect to $t$. Substituting finite-dimensional
approximations of $u$ and $v$ into these formulas, 
we obtained $U_a$ and computed $C_a$ and $D_a$ using
\eqref{eq_112}. We evaluated $A$ and $B$ directly using the zeta-function and its derivative. We
used data on the zeros of the zeta-function only to draw the horizontal lines for comparison
in Figure~\ref{fig:numzeros}.

The computations cover $0\le a\le0.66$. For $0<a\le0.35$, we used the first basis in
\eqref{eq_801} (up to $M=8192$, mainly in double precision); for $0.35<a\le0.66$, we used
the second basis (up to $N=4096$, mainly in quadruple precision). We compared the results for
different numbers of basis elements and levels of arithmetic precision and checked that the
Gram matrices are positive definite and that the results are consistent with $\det
U_a(z)=1$. The quantity $m_a$ in \eqref{eq_213} grows rapidly as $a$ increases. For example,
the values at $a=0.35,~0.45,~0.55,~0.66$ are approximately $4.64\times10^2$,
$3.78\times10^4$, $1.22\times10^7$, and $4.37\times10^{10}$, respectively.

\subsection{Results of the computations}

\begin{figure}[htbp]
 \centering
 \includegraphics[width=.95\linewidth]{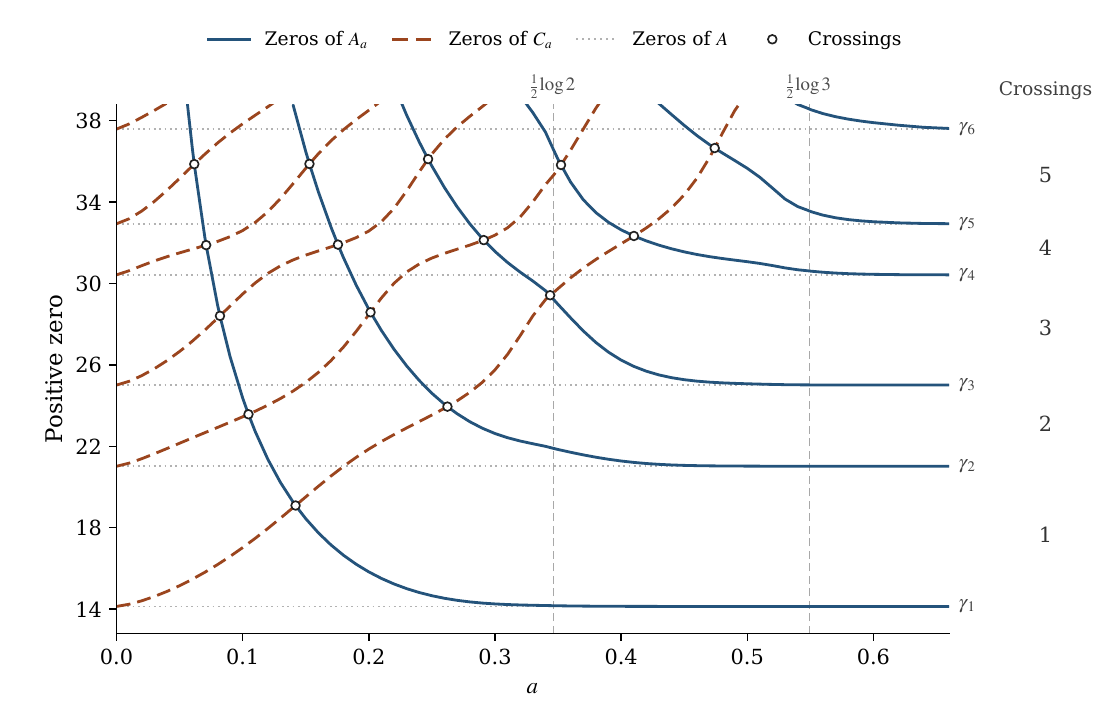}
\caption{Motion of the positive zeros of $A_a$ and $C_a$.}\label{fig:numzeros}
\end{figure}

Figure~\ref{fig:numzeros} shows the motion of the positive zeros of $A_a$ and $C_a$. For each
$a$, we found the positive zeros from the sign changes of $A_a$ and $C_a$ and joined
corresponding zeros. As $a$ increases, the positive zeros of $A_a$ decrease and approach the
positive imaginary parts of the nontrivial zeros of the zeta-function, while the positive
zeros of $C_a$ increase. Circles indicate the crossings of the trajectories of the zeros of
$A_a$ and $C_a$. In the first five intervals $(\gamma_s,\gamma_{s+1})$ ($1\le s\le5$), we
observe $1,2,3,4,5$ crossings, respectively. These observations agree with the results of
Theorem~\ref{thm_504} under RH and SC concerning the monotonicity and limits of the
zeros and the number of crossings.
The term corresponding to a prime power $n$ in \eqref{eq_201} starts to contribute to the
local Weil quadratic form when $2a>\log n$. The vertical dashed lines in
Figure~\ref{fig:numzeros} indicate $a=(1/2)\log2,~(1/2)\log3$. Even after the terms
corresponding to the primes $2,3$ start to contribute to the local Weil quadratic form, we
observe that the positive zeros of $A_a$ continue to decrease and those of $C_a$ continue to
increase.
\medskip

Under RH and SC, Theorem~\ref{thm_404} gives $C_a(z)/A(0)\to1$ and $D_a(z)/A(0)\to0$ locally
uniformly on $\C$ as $a\to\infty$.

\begin{figure}[htbp]
 \centering
 \includegraphics[width=.98\linewidth]{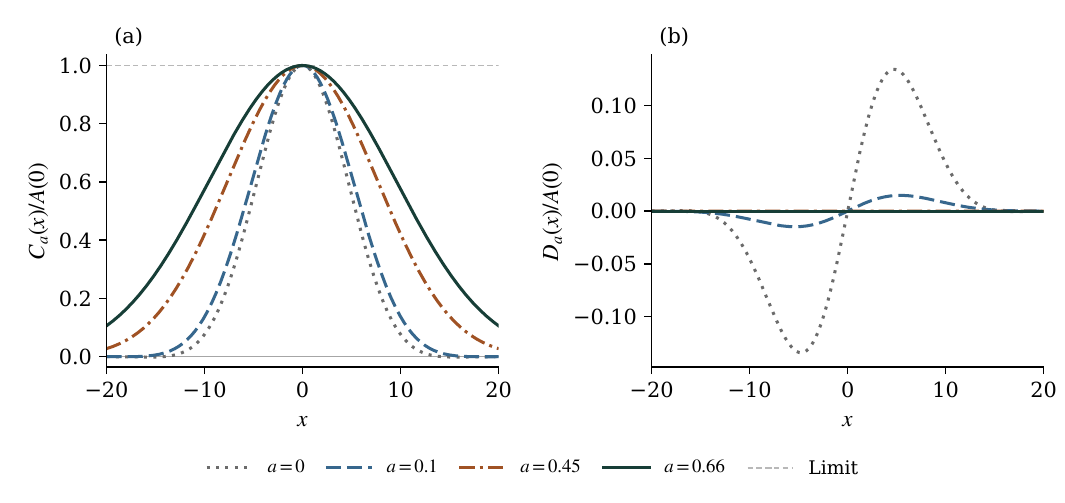}
\caption{Variation of $C_a(x)/A(0)$ and $D_a(x)/A(0)$ on the real line.}
 \label{fig:numflat}
\end{figure}

Figure~\ref{fig:numflat} shows graphs of $C_a(x)/A(0)$ and $D_a(x)/A(0)$ on the real line for
$a=0,~0.10,~0.45,~0.66$. The value $a=0$ corresponds to the initial state. At $a=0.10$, no
terms corresponding to prime powers in \eqref{eq_201} contribute; at $a=0.45$, only the term
corresponding to the prime $2$ contributes; at $a=0.66$, the terms corresponding to the primes
$2$ and $3$ contribute. As $a$ increases, we see that the values of $C_a(x)/A(0)$ approach $1$,
starting near the origin, and those of $D_a(x)/A(0)$ approach $0$.
\FloatBarrier

\bigskip

\noindent\textbf{Acknowledgment.}
This work was supported by JSPS KAKENHI Grant Number JP23K03050.

\bigskip

\noindent\begin{minipage}{\linewidth}
Department of Mathematics, School of Science, Institute of Science Tokyo\\
2-12-1 Ookayama, Meguro-ku, Tokyo 152-8551, Japan\\[2pt]
Email: {\tt msuzuki@math.sci.isct.ac.jp}
\end{minipage}


\begin{thebibliography}{99}
%
\bibitem{BiSo87}
M. S. Birman, M. Z. Solomjak,
\newblock{Spectral theory of self-adjoint operators
in Hilbert space},
Mathematics and its Applications, 5,
D. Reidel Publishing Co., Dordrecht, 1987.
%
\bibitem{Bo01}
E. Bombieri,
\newblock{Remarks on Weil's quadratic functional
in the theory of prime numbers. I},
\newblock{\it Atti Accad. Naz. Lincei Cl. Sci.
Fis. Mat. Natur. Rend. Lincei (9) Mat. Appl.}
\newblock{{\bf 11} (2000), no. 3, 183--233}.
%
\bibitem{Burnol} J.-F. Burnol, 
Scattering, determinants, hyperfunctions in relation to $\Gamma(1-s)/\Gamma(s)$, \\
\url{https://arxiv.org/abs/math/0602425}
%
\bibitem{CC23}
A. Connes, C. Consani,
\newblock{Spectral triples and $\zeta$-cycles},
\newblock{\it Enseign. Math.} (2)
\newblock{{\bf 69} (2023), 93--148}.
%
\bibitem{CCM25}
A. Connes, C. Consani, H. Moscovici,
\newblock{Zeta spectral triples},
\newblock{in {\it Applications of Noncommutative Geometry to Gauge Theories,
Field Theories, and Quantum Space-Time}},
\newblock{EMS Ser. Lect. Math. {\bf 37} (2026)}.
%
\bibitem{dB61II}
L. de Branges, Some Hilbert spaces of entire functions. II,
\textit{Trans. Amer. Math. Soc.} \textbf{99} (1961), 118--152.
%
\bibitem{dB62IV}
L. de Branges,
\newblock{Some Hilbert spaces of entire functions. IV},
\newblock{\it Trans. Amer. Math. Soc.}
\newblock{{\bf 105} (1962), 43--83}.
%
\bibitem{dB} L. de Branges, \textit{Hilbert Spaces of Entire Functions}, Prentice-Hall, 1968.
%
\bibitem{KL} M. G. Krein and H. Langer, Continuation of Hermitian positive definite functions and related questions, \textit{Integral Equations Operator Theory} \textbf{78} (2014), 1--69.
%
\bibitem{Kusis} P. Kusis, A derivation of the Cartwright--Levinson theorem from the theorem of Kolmogorov, \textit{Zap. Nauchn. Sem. LOMI} \textbf{135} (1984), 76--86.
%
\bibitem{Lagarias} J. C. Lagarias, Hilbert spaces of entire functions and Dirichlet $L$-functions, in \textit{Frontiers in Number Theory, Physics, and Geometry I: On Random Matrices, Zeta Functions, and Dynamical Systems}, Springer, 2006, 365--377.
%
\bibitem{LagariasMorse} J. C. Lagarias, The Schr\"odinger operator with Morse potential on the right half-line, \textit{Commun. Number Theory Phys.} \textbf{3} (2009), 323--361.
%
\bibitem{jfa21} M. Suzuki, Hamiltonians arising from L-functions in the Selberg class, \textit{J. Funct. Anal.} \textbf{281} (2021), 109116.
%
\bibitem{Su23g}
M. Suzuki, Aspects of the screw function corresponding
to the Riemann zeta-function,
\textit{J. Lond. Math. Soc.} (2)
\textbf{108} (2023), 1448--1487.
%
\bibitem{aif} M. Suzuki, Chains of reproducing kernel Hilbert spaces generated by unimodular functions, \textit{Ann. Inst. Fourier} \textbf{75} (2025), 1463--1508.
%
\bibitem{cjm} M. Suzuki, On the Hilbert space derived from the Weil distribution, 
\textit{Canad. J. Math.}, First View (2025), 1--24.
%
\bibitem{elf}
M. Suzuki, Weil's quadratic form via the screw function,
arXiv:2606.09096 (2026).
%
\bibitem{wolf}
M. Suzuki, Spectral convergence associated with Weil's quadratic form,
arXiv:2610.32704 (2026).
%
\bibitem{vierz}
M. Suzuki, The local Weil explicit formula and related structures,
arXiv:2611.33001 (2026).
%
\bibitem{We52}
A. Weil,
\newblock{Sur les ``formules explicites'' de la th\'eorie des nombres premiers},
\newblock{\it Medd. Lunds Univ. Mat. Sem.},
\newblock{Tome suppl\'ementaire (1952), 252--265}.
%
\bibitem{Win95}
H. Winkler,
\newblock{The inverse spectral problem for canonical systems},
\newblock{\it Integral Equations Operator Theory}
\newblock{{\bf 22} (1995), 360--374}.
%
\bibitem{Wor15}
H. Woracek,
\newblock{de Branges spaces and growth aspects},
\newblock{in {\it Operator Theory}, D. Alpay (ed.)},
\newblock{Springer, Basel, 2015, 489--523}.
%
\bibitem{Yo92}
H. Yoshida,
\newblock{On Hermitian forms attached to zeta functions},
\newblock{\it Zeta Functions in Geometry (Tokyo, 1990)},
\newblock{281--325, Adv. Stud. Pure Math., 21},
\newblock{Kinokuniya, Tokyo, 1992}.
%
\end{thebibliography}
\end{document}